\documentclass[11pt,a4paper]{article}
\usepackage[T1]{fontenc}
\usepackage{lmodern,amsmath,amssymb,amsthm,mathtools}
\usepackage[margin=25mm]{geometry}
\usepackage{indentfirst}
\usepackage[hidelinks]{hyperref}
\hypersetup{pdftitle={Schauder Estimates for Parabolic SPDEs with General Noise}}

\numberwithin{equation}{section}
\newtheorem{theorem}{Theorem}[section]
\newtheorem{proposition}[theorem]{Proposition}
\newtheorem{lemma}[theorem]{Lemma}

\theoremstyle{definition}
\newtheorem{assumption}{Assumption}[section]
\newtheorem{definition}{Definition}[section]
\newtheorem{remark}{Remark}[section]
\newtheorem{example}{Example}[section]
\theoremstyle{plain}
\newcommand{\T}{\mathbb T}
\newcommand{\R}{\mathbb R}
\newcommand{\E}{\mathbb E}
\newcommand{\F}{\mathcal F}
\newcommand{\ess}{\operatorname*{ess\,sup}}
\DeclareMathOperator{\supp}{supp}
\title{\bfseries Schauder Estimates for Parabolic SPDEs\\[4pt]
  with General Noise}
\author{%
  Shanjian Tang\thanks{Department of Finance and Control Sciences, School of
  Mathematical Sciences, Fudan University, Shanghai 200433, China.
  \textit{E-mail:} \texttt{sjtang@fudan.edu.cn}.
  Shanjian Tang was partially supported by the National Natural Science
  Foundation of China (Nos.~12631016 and~11631004) and by the
  Key Laboratory of Mathematics for Nonlinear Sciences (Fudan University),
  Ministry of Education, 220 Handan Road, Shanghai 200433, China.}
  \and
  Yuyang Ye\thanks{Corresponding author. Department of Finance and Control
  Sciences, School of Mathematical Sciences, Fudan University, Shanghai
  200433, China. \textit{E-mail:} \texttt{yyye22@m.fudan.edu.cn}.}}
\date{}

\begin{document}
\abovedisplayskip=6pt plus 1pt minus 1pt
\belowdisplayskip=6pt plus 1pt minus 1pt
\abovedisplayshortskip=3pt
\belowdisplayshortskip=4pt
\maketitle

\begin{abstract}
We establish a fundamental Schauder estimate for linear parabolic stochastic partial
differential equations on the torus with general noise.
All coefficients and data may be random, and the noise is allowed to
depend on the gradient of the solution. The estimate controls the spatial H\"older
norm of the solution's second derivatives uniformly in time. The proof
combines spatial localization at a frequency-dependent scale with a
maximal inequality for families of continuous martingales. As a
consequence, we prove the well-posedness of the corresponding Cauchy
problem in the class of classical solutions.

\end{abstract}

\section{Introduction}\label{sec:intro}

In this paper, we study the Cauchy problem for linear parabolic
stochastic partial differential equations (SPDEs) with
general noise
\begin{equation}\label{eq:spde}
 \left\{
 \begin{alignedat}{2}
 &du_t=(a_t^{ij}\partial_{ij}u_t+b_t^i\partial_i u_t+c_tu_t+f_t)\,dt\\
 &\phantom{du_t={}}+(\sigma_t^{i\ell}\partial_i u_t+\eta_t^\ell u_t+g_t^\ell)\,dW_t^\ell,
       \qquad &&(t,x)\in(0,T]\times\T^n,\\
 &u(0,x)=u_0(x), &&x\in\T^n,
 \end{alignedat}
 \right.
\end{equation}
where $\T^n=(\R/2\pi\mathbb Z)^n$ is the $n$-dimensional torus,
$T>0$ is fixed and $W=(W^1,\ldots,W^m)^\top$ is an $m$-dimensional
Brownian motion.
The random fields \(a\), \(b\), \(c\), \(\sigma\), and \(\eta\) take values in
\(\R^{n\times n}\), \(\R^n\), \(\R\), \(\R^{n\times m}\), and \(\R^m\),
respectively. The initial datum \(u_0\) and the drift forcing term \(f\)
are real-valued, and the stochastic forcing term \(g\) takes values in
\(\R^m\). All of these data may be random.
We write $\partial_i=\partial_{x_i}$ and
$\partial_{ij}=\partial_i\partial_j$.
We use the Einstein summation convention over repeated spatial indices
$i,j=1,\ldots,n$ and noise indices $\ell=1,\ldots,m$.

The \(L^p\)-theory of parabolic SPDEs is well developed
(see, e.g.,~\cite{AgrestiVeraar2024,Du2020,Krylov1996,Krylov1999,KrylovLototsky1999,KrylovRozovskii1981,NVW2012}).
Although Sobolev embedding yields spatial H\"older regularity, obtaining
\(C^{2+\alpha}\) regularity in this way generally requires additional
regularity assumptions on the data. Krylov~\cite{Krylov1999} posed the
problem of developing a sharp \(C^{2+\alpha}\)-theory for parabolic SPDEs.

When the coefficients and data are deterministic and \(\sigma=\eta=g=0\),
the equation~\eqref{eq:spde} reduces to the parabolic Cauchy problem
\[
 \partial_tu_t=a_t^{ij}\partial_{ij}u_t+b_t^i\partial_i u_t+c_tu_t+f_t,
 \qquad u(0)=u_0.
\]
The key to the \(C^{2+\alpha}\)-theory for this problem is an a priori
estimate known as the Schauder estimate
(see Krylov~\cite[Section~8.9]{KrylovHolder1996}). For uniformly parabolic
equations with coefficients that are measurable in time and spatially
\(\alpha\)-H\"older continuous uniformly in \(t\), \(0<\alpha<1\), Schauder theory
yields the estimate (see Lorenzi~\cite{Lorenzi2000} for the whole-space
case)
\[
 \|u\|_{L^\infty_t C_x^{2+\alpha}}
 +\|\partial_t u\|_{L^\infty_t C_x^\alpha}
 \le C\bigl(\|f\|_{L^\infty_t C_x^\alpha}
           +\|u_0\|_{C_x^{2+\alpha}}\bigr).
\]

In the stochastic setting, the solution of~\eqref{eq:spde} is not
necessarily differentiable in time. We therefore ask how the spatial
regularity of \(f\) and \(g\) controls the spatial H\"older norm of
\(D^2u\) uniformly on \([0,T]\), even when both forcing terms are
merely measurable in time.
More precisely, given random data \(u_0\), \(f\), and \(g\) satisfying
suitable regularity assumptions, we seek a classical solution
\(u:\Omega\times[0,T]\times\T^n\to\R\) together with an estimate for
\begin{equation}\label{eq:holder-moment}
 \E\!\left[
   \sup_{0\le t\le T}
   \sup_{x\ne y\in\T^n}
   \frac{|D^2u_t(x)-D^2u_t(y)|^p}{d(x,y)^{p\alpha}}
 \right],\qquad 1\le p<\infty,
\end{equation}
where \(d(x,y)\) denotes the distance on \(\T^n\).

Rozovskii~\cite{Rozovskii1975} obtained early results on classical
solutions of parabolic SPDEs, including the continuity of the second
spatial derivatives. Pascucci and Pesce~\cite{PascucciPesce2020}
established classical solvability for equations with gradient noise.
For estimates of \(u\) itself, we refer to
\cite{DareiotisGerencser2017,DenisMatoussiStoica2005} for supremum
bounds and to~\cite{ASV,Gerencser2019,HWW} for pathwise H\"older
continuity.

Moment estimates for the time supremum of spatial H\"older norms
of order \(2+\alpha\) have been established in
\cite{DebusscheDeMoorHofmanova2015,LeahyMikulevicius2016}.
Debussche, de~Moor and Hofmanov\'a~\cite{DebusscheDeMoorHofmanova2015}
considered quasilinear parabolic SPDEs with noise coefficients
independent of \(Du\), under suitable smoothness and compatibility
conditions. For linear stochastic integro-differential equations,
Leahy and Mikulevi\v{c}ius~\cite[Theorem~2.2]{LeahyMikulevicius2016}
obtained weighted estimates assuming spatial H\"older regularity
of order strictly greater than \(2+\alpha\) for the forcing term.

Our main contribution is the sharp Schauder estimate
for classical solutions of~\eqref{eq:spde}, which controls
\eqref{eq:holder-moment} for every \(1\le p<\infty\) with the same
spatial H\"older exponent \(\alpha\) as the drift forcing term \(f\).
For \(g\), we impose the same logarithmic
refinement of spatial \(C^{1+\alpha}\) regularity as for \(\sigma\) and
\(\eta\). Under Assumption~\ref{assumption:coeff}, this estimate yields
existence and uniqueness of a classical solution in the class specified
in Theorem~\ref{th:main}.
To the best of our knowledge, this is the first estimate of this form
for spatially varying gradient noise with random initial data and
random forcing.

Several works have developed Schauder-type well-posedness in H\"older
spaces with values in \(L^p(\Omega)\). Mikulevi\v{c}ius~\cite{Mikulevicius2000}
established well-posedness in these spaces for equations with deterministic
leading coefficients and no gradient noise. Du and Liu~\cite{DuLiu2019}
addressed Krylov's problem for quasi-classical solutions by establishing
sharp Schauder estimates and well-posedness in these spaces for
\(2\le p<\infty\), allowing both the leading coefficients and the gradient
noise to be random. Related results include systems~\cite{DuLiuZhang2020},
higher-order equations~\cite{WangDu2020}, Dirichlet
problems~\cite{DuDirichlet,MikuleviciusPragarauskas2003}, and backward
SPDEs~\cite{TangWei2016}.

A key difficulty in the proof lies in the spatial dependence of the gradient
noise. A viable approach is to compose the solution with a stochastic
flow of diffeomorphisms and apply the It\^o--Wentzell formula to remove
the gradient noise. The transformed coefficients involve spatial
derivatives of the flow and its inverse, which require strong
regularity on \(\sigma\).
For instance, Pascucci and Pesce~\cite{PascucciPesce2020} assumed spatial
\(C^{3+\alpha}\) regularity of \(\sigma\) and combined this approach
with the parametrix method to construct a fundamental solution.
Agresti, Sauerbrey and Veraar~\cite{ASV} used stochastic flows to establish
De Giorgi--Nash--Moser estimates for SPDEs with smooth transport noise.
For related applications to boundary regularity and stochastic
integro-differential equations, see~\cite{Gerencser2019}
and~\cite{LeahyMikulevicius2016}, respectively.

We combine the Littlewood--Paley characterization of the H\"older norm with
the method of freezing coefficients used in stochastic Schauder and Besov
estimates (see, e.g.,~\cite{DuLiu2019,ZhangZhang2024}). For the frozen
equation, the stochastic evolution operator restricted to each frequency band
is invertible, which yields an explicit formula for each block. Using the
compactness of \(\T^n\), we discretize space on a finite grid at each
frequency level and apply the maximal inequality of Cox and van
Winden~\cite{CoxVanWinden} to the corresponding family of martingales.
This gives a joint estimate over space, time and frequency at the cost of a logarithmic
loss. The key is to choose a localization radius that decreases with
frequency, so that the error in freezing the gradient noise decays fast
enough to compensate for this loss, while the localization errors remain of
lower order. For \(\sigma\), \(\eta\), and \(g\), only a logarithmic
refinement of spatial \(C^{1+\alpha}\) regularity is required. The method
may also extend to SPDEs involving the fractional Laplacian or other
nonlocal operators.

The paper is organized as follows. In Section~\ref{sec:prelim}, we state
our main theorem and reduce its proof to an a priori Schauder estimate.
Section~\ref{sec:high-frequency} establishes a maximal estimate over
time and frequency for SPDEs with spatially constant coefficients.
In Section~\ref{sec:solvability}, we prove the Schauder estimate for
variable coefficients by applying this bound to the localized equations
with frozen coefficients.

\section{Main result}\label{sec:prelim}

\subsection{Notations and main theorem}\label{sec:notation}\label{sec:main}

Fix \(0<\alpha<1\) and \(0<T<\infty\). Let
\((\Omega,\F,(\F_t)_{0\le t\le T},\mathbb P)\) be a filtered probability
space satisfying the usual conditions and supporting an \(m\)-dimensional
\((\F_t)\)-Brownian motion \(W=(W^1,\ldots,W^m)^\top\). Throughout the paper,
all processes are assumed to be progressively measurable, and the initial
datum \(u_0\) is assumed to be \(\F_0\)-measurable.
For simplicity, we write \(L_\omega^p=L^p(\Omega)\).

For vectors \(x\) and \(y\) in a Euclidean space, we write \(x\cdot y\) for
their inner product. For matrices \(M\) and \(N\) of the same size, we write
\(M:N:=\operatorname{tr}(M^\top N)\). In~\eqref{eq:spde}, we therefore have
\[
 a:D^2u=\sum_{i,j=1}^n a^{ij}\partial_{ij}u,\qquad
 (\sigma^\top Du)^\ell=\sum_{i=1}^n\sigma^{i\ell}\partial_i u,\quad
 1\le\ell\le m.
\]

Let \(d(x,y)\) denote the distance between \(x,y\in\T^n\).
For \(0<\beta<1\), we use the notation
\[
 [h]_{C^\beta}:=\sup_{x\ne y}\frac{|h(x)-h(y)|}{d(x,y)^\beta}.
\]
For each integer \(k\ge0\), \(C^{k+\beta}(\T^n)\) denotes the space
of all functions \(h\in C^k(\T^n)\) such that
\[
 \|h\|_{C^{k+\beta}}:=\|h\|_{C^k}+[D^kh]_{C^\beta}<\infty.
\]
Here \(D^0h=h\), and \(\|h\|_\infty\) denotes the spatial supremum norm.

For \(1\le p<\infty\), \(L^p(\T^n)\) denotes the usual Lebesgue space
of measurable functions \(h\) on \(\T^n\) such that
\[
 \|h\|_{L^p(\T^n)}:=\Bigl(\int_{\T^n}|h(x)|^p\,dx\Bigr)^{1/p}<\infty.
\]

For \(\gamma\ge0\), the H\"older space with logarithmic smoothness
\(C^{1,\alpha,\gamma}(\T^n)\) consists of all \(h\in C^1(\T^n)\) such that
\[
 \|h\|_{C^{1,\alpha,\gamma}}
 :=\|h\|_{C^1}
   +\sup_{0<d(x,y)\le1/2}
    (1-\log d(x,y))^\gamma
    \frac{|Dh(x)-Dh(y)|}{d(x,y)^\alpha}<\infty.
\]
For details, see~\cite[(4.6)]{DRS1979}, \cite[Definition~9.1]{BdV2018}
and~\cite[(14.6)]{DT2023}.
When the domain is \(\T^n\), we write \(L^2=L^2(\T^n)\),
\(C^s=C^s(\T^n)\) and \(C^{1,\alpha,\gamma}=C^{1,\alpha,\gamma}(\T^n)\)
for short.

For \(\gamma=0\), this norm is equivalent to the usual \(C^{1+\alpha}\)-norm.
For \(\gamma>0\) and \(0<\delta<1-\alpha\), we have the embeddings
\[
 C^{1+\alpha+\delta}\hookrightarrow C^{1,\alpha,\gamma}
 \subsetneq C^{1+\alpha}.
\]

Let \(X\) be a Banach space.
For \(1\le p<\infty\), \(L^p(\Omega;L^\infty(0,T;X))\) consists of all
\(X\)-valued processes \(h\) satisfying
\[
 \|h\|_{L^p(\Omega;L^\infty(0,T;X))}^p
 :=\E\!\left[
   \Bigl(\operatorname*{ess\,sup}_{0\le t\le T}\|h_t\|_X\Bigr)^p
 \right]<\infty.
\]

The purpose of this paper is to establish a sharp $C^{2+\alpha}$-theory
for equation~\eqref{eq:spde}. To state our main result, we first clarify
the definition of solutions.

\begin{definition}[Classical solution]\label{def:classical}
A real-valued random field $u:\Omega\times[0,T]\times\T^n\to\R$ is a
\emph{classical solution} of~\eqref{eq:spde} if, for almost every $\omega$
and every $t\in[0,T]$,
\[
 u_t(\omega,\cdot)\in C^2(\T^n)
 \quad\text{and}\quad
 \lim_{s\to t}\|u_s(\omega,\cdot)-u_t(\omega,\cdot)\|_{C^2(\T^n)}=0,
\]
and if, for each $x\in\T^n$, we have $\mathbb P$-a.s.
\begin{equation}\label{eq:integral}
 \begin{aligned}
 u_t(x)={}&u_0(x)+\int_0^t
   \bigl(a_s:D^2u_s+b_s\cdot Du_s+c_su_s+f_s\bigr)(x)\,ds\\
 &+\int_0^t\bigl(\sigma_s^\top Du_s+\eta_su_s+g_s\bigr)(x)\cdot dW_s,
 \qquad \forall t\in[0,T].
 \end{aligned}
\end{equation}
\end{definition}

We assume the uniform super-parabolicity and impose the following spatial
regularity conditions on the coefficients.

\begin{assumption}\label{assumption:coeff}
The coefficients in~\eqref{eq:spde}
\[
 (a,b,c,\sigma,\eta):\Omega\times[0,T]\times\T^n
 \to\R^{n\times n}\times\R^n\times\R\times\R^{n\times m}\times\R^m
\]
satisfy, for almost every $(\omega,t)\in\Omega\times[0,T]$,
\begin{equation}\label{eq:coeff}
 \begin{aligned}
 &a_t=a_t^\top,\qquad a_t-\tfrac12\sigma_t\sigma_t^\top\ge\lambda I_n,\\
 &\|a_t\|_{C^\alpha}+\|b_t\|_{C^\alpha}+\|c_t\|_{C^\alpha}
  +\|\sigma_t\|_{C^{1,\alpha,1/2}}
  +\|\eta_t\|_{C^{1,\alpha,1/2}}\le K,
 \end{aligned}
\end{equation}
where $\lambda>0$ and $K<\infty$ are deterministic constants.
\end{assumption}

Throughout the paper, \(C\) denotes a positive deterministic constant
whose value may vary from line to line; subscripts indicate additional
dependence. We now state our fundamental result.

\begin{theorem}[Schauder solvability and estimate]\label{th:main}
Let $1\le p<\infty$. Under Assumption~\ref{assumption:coeff}, if
$u_0\in L^p(\Omega;C^{2+\alpha}(\T^n))$,
$f\in L^p\big(\Omega;L^\infty(0,T;C^\alpha(\T^n))\big)$, and
$g\in L^p\big(\Omega;L^\infty(0,T;C^{1,\alpha,1/2}(\T^n;\R^m))\big)$,
then there exists a unique classical solution $u$ to~\eqref{eq:spde}
satisfying
\begin{equation}\label{eq:main}
 \E\!\Bigl[\sup_{0\le t\le T}\|u_t\|_{C^{2+\alpha}}^p\Bigr]
 \le C\,\E\!\Bigl[\|u_0\|_{C^{2+\alpha}}^p+
 \ess_{0\le t\le T}\bigl(\|f_t\|_{C^\alpha}^p+
 \|g_t\|_{C^{1,\alpha,1/2}}^p\bigr)\Bigr],
\end{equation}
where $C=C(n,m,p,\alpha,\lambda,K,T)$.
\end{theorem}

\begin{remark}\label{rem:time-supremum}
To prove~\eqref{eq:main}, it suffices to establish the weaker estimate
\[
 \begin{aligned}
 &\|u\|_{L^p(\Omega;L^\infty(0,T;C^{2+\alpha}))}\\
 \le{}& C\Bigl(\|u_0\|_{L^p(\Omega;C^{2+\alpha})}
       +\|f\|_{L^p(\Omega;L^\infty(0,T;C^\alpha))}
       +\|g\|_{L^p(\Omega;L^\infty(0,T;C^{1,\alpha,1/2}))}\Bigr).
 \end{aligned}
\]
Indeed, since $u$ has continuous $C^2$-valued paths $\mathbb P$-a.s.,
\[
 [D^2u_t]_{C^\alpha}
 =\sup_{x\ne y}\frac{|D^2u_t(x)-D^2u_t(y)|}{d(x,y)^\alpha}
\]
is lower semicontinuous in $t$ as a supremum of continuous functions.
Since $t\mapsto\|u_t\|_{C^2}$ is continuous, $t\mapsto\|u_t\|_{C^{2+\alpha}}$
is also lower semicontinuous. Thus, almost surely,
\[
 \sup_{0\le t\le T}\|u_t\|_{C^{2+\alpha}}
 =\ess_{0\le t\le T}\|u_t\|_{C^{2+\alpha}}.
\]

In general, the solution $u$ in Theorem~\ref{th:main} need not have
continuous paths in $C^{2+\alpha}$, but it has continuous paths in
$C^{2+\beta}$ for every $0<\beta<\alpha$. Indeed, interpolation gives
\[
 \|u_t-u_s\|_{C^{2+\beta}}
 \le C\|u_t-u_s\|_{C^2}^{1-\beta/\alpha}
       \Bigl(\sup_{0\le\rho\le T}\|u_\rho\|_{C^{2+\alpha}}\Bigr)^{\beta/\alpha}.
\]
\end{remark}

Estimate~\eqref{eq:main} in Theorem~\ref{th:main} does not hold in
general on unbounded domains.
Spatial unboundedness of solutions to stochastic heat equations driven
by space-time white noise or spatially colored Gaussian noise has been
studied in~\cite{ConusJosephKhoshnevisan2013,ConusEtAl2013}. The following
example illustrates the importance of spatial compactness for the
Schauder estimate~\eqref{eq:main}.

\begin{example}\label{ex:whole-space}
Let $W$ be a one-dimensional Brownian motion and consider the stochastic heat equation
\begin{equation}\label{eq:whole-space-heat}
 \begin{cases}
  du_t(x)=\partial_{xx}u_t(x)\,dt+g_t(x)\,dW_t,
     & (t,x)\in(0,1]\times\R,\\
  u_0(x)=0, & x\in\R
 \end{cases}
\end{equation}
with $g_t(x)=\sqrt{2}\,e^{(1-t)t^2}\sin(tx)$.
Note that $\sup_{0\le t\le1}\|\partial_x^k g_t\|_\infty$ is finite for
every integer $k\ge0$. In particular, we have
\[
 \sup_{0\le t\le1}\|g_t\|_{C^{1,\alpha,1/2}(\R)}<\infty.
\]
At time $t=1$, the heat semigroup gives
\[
 u_1(x)=\int_0^1\bigl(e^{(1-s)\partial_{xx}}g_s\bigr)(x)\,dW_s
       =\sqrt{2}\int_0^1\sin(sx)\,dW_s.
\]
For integers $k,\ell\ge1$, It\^o's isometry yields
\[
 \E[u_1(k\pi)u_1(\ell\pi)]
 =2\int_0^1\sin(k\pi s)\sin(\ell\pi s)\,ds
 =\begin{cases}
  1, & \text{if } k=\ell,\\
  0, & \text{if } k\ne\ell.
 \end{cases}
\]
Thus the jointly Gaussian random variables $(u_1(k\pi))_{k\ge1}$
are independent and standard normal. Consequently,
\[
 \sup_{x\in\R}|u_1(x)|\ge\sup_{k\ge1}|u_1(k\pi)|=\infty
 \qquad\mathbb P\text{-a.s.}
\]
Hence the Schauder estimate~\eqref{eq:main} need not hold on $\R$.
\end{example}

\subsection{Existence of a classical solution}\label{sec:classical}

In this subsection, we prove the existence of a classical solution
to~\eqref{eq:spde}. A standard approach is to approximate the coefficients
and data by functions that are smooth in $x$. To shorten the proof,
we use the existence theorem and Schauder estimate of Du and
Liu~\cite[Theorems~1.1 and~1.3]{DuLiu2019} for quasi-classical solutions.

Set $Q_T=[0,T]\times\T^n$. We adapt the notion of a quasi-classical
solution introduced by Du and Liu~\cite[Definition~1]{DuLiu2019}
to~\eqref{eq:spde}.

\begin{definition}[Quasi-classical solution]\label{def:quasi-classical}
Given $2\le p<\infty$, we call a predictable random field
$u:\Omega\times[0,T]\times\T^n\to\R$ a
\emph{quasi-classical solution} of~\eqref{eq:spde} if the following
conditions hold.
\begin{enumerate}
 \renewcommand{\labelenumi}{\textup{(\roman{enumi})}}
 \item For each $t\in(0,T]$, the map
 \[
  \T^n\ni x\longmapsto u_t(x)\in L_\omega^p
 \]
 is twice strongly differentiable.
 \item For each $x\in\T^n$, we have~\eqref{eq:integral}
 $\mathbb P$-a.s. for all $t\in[0,T]$. Here the spatial derivatives
 are taken in the strong sense in $L_\omega^p$.
\end{enumerate}
\end{definition}

For $2\le p<\infty$ and $k\in\mathbb N^+\cup\{0\}$, we let
$C_x^{k+\alpha}(Q_T;L_\omega^p)$ consist of all
predictable random fields $h$ with finite norm
\[
 \|h\|_{C_x^{k+\alpha}(Q_T;L_\omega^p)}
 :=\sum_{\ell=0}^k\sup_{(t,x)\in Q_T}\|D^\ell h_t(x)\|_{L_\omega^p}
 +\sup_{\substack{0\le t\le T\\x\ne y}}
 \frac{\|D^k h_t(x)-D^k h_t(y)\|_{L_\omega^p}}{d(x,y)^\alpha},
\]
where the spatial derivatives are taken in the strong sense in $L_\omega^p$.
Similarly, let $C_{x,t}^{2+\alpha,\alpha/2}(Q_T;L_\omega^p)$ consist
of all predictable random fields $h$ with finite norm
\[
 \begin{aligned}
 \|h\|_{C_{x,t}^{2+\alpha,\alpha/2}(Q_T;L_\omega^p)}
 &:=\sum_{\ell=0}^2\sup_{(t,x)\in Q_T}\|D^\ell h_t(x)\|_{L_\omega^p}\\
 &\quad+\sup_{(t,x)\neq(s,y)\in Q_T}
 \frac{\|D^2h_t(x)-D^2h_s(y)\|_{L_\omega^p}}
      {\bigl(d(x,y)+|t-s|^{1/2}\bigr)^\alpha}.
 \end{aligned}
\]
Here we use the Euclidean norm for vector-valued fields.

\begin{remark}\label{rem:holder-embedding}
For $2\le p<\infty$, let
\[
 h\in L^p\bigl(\Omega;C([0,T];C^2)\bigr)
 \cap L^p\bigl(\Omega;L^\infty(0,T;C^{2+\alpha})\bigr)
\]
be a continuous $C^2$-valued adapted process.
Taking the $L_\omega^p$ norm of each H\"older quotient gives
\[
 \sup_{0\le t\le T}\sup_{x\ne y}
 \frac{\|D^2h_t(x)-D^2h_t(y)\|_{L_\omega^p}}{d(x,y)^\alpha}
 \le \Bigl\|\sup_{0\le t\le T}[D^2h_t]_{C^\alpha}\Bigr\|_{L_\omega^p}.
\]
The left-hand side is the spatial H\"older seminorm of $D^2h$ in
the sense of Du and Liu~\cite[Definition~2]{DuLiu2019}. For $h=u$,
the right-hand side is controlled by~\eqref{eq:main}.
Estimating the other derivatives in the same way, we obtain
\begin{equation}\label{eq:holder-embedding-estimate}
 \|h\|_{C_x^{2+\alpha}(Q_T;L_\omega^p)}
 \le C\Bigl\|\sup_{0\le t\le T}\|h_t\|_{C^{2+\alpha}}\Bigr\|_{L_\omega^p}.
\end{equation}
By the argument in Remark~\ref{rem:time-supremum}, the right-hand side
of~\eqref{eq:holder-embedding-estimate} equals
$C\|h\|_{L^p(\Omega;L^\infty(0,T;C^{2+\alpha}))}$.
This proves the following continuous embedding for adapted processes
\begin{equation}\label{eq:holder-embedding}
 L^p\bigl(\Omega;C([0,T];C^2)\bigr)
 \cap L^p\bigl(\Omega;L^\infty(0,T;C^{2+\alpha})\bigr)
 \hookrightarrow C_x^{2+\alpha}(Q_T;L_\omega^p).
\end{equation}
\end{remark}

We use the following periodic version of the result of Du and
Liu~\cite[Theorem~1.1]{DuLiu2019}.

\begin{lemma}\label{lem:quasi-classical}
Let $2\le q<\infty$. Under Assumption~\ref{assumption:coeff},
if $u_0\in C^{2+\alpha}(\T^n;L_\omega^q)$,
$f\in C_x^\alpha(Q_T;L_\omega^q)$, and
$g\in C_x^{1+\alpha}(Q_T;L_\omega^q)$, then~\eqref{eq:spde}
admits a unique quasi-classical solution
$u\in C_{x,t}^{2+\alpha,\alpha/2}(Q_T;L_\omega^q)$.
\end{lemma}
\begin{proof}
If $u_0=0$, we first extend the coefficients and forcing terms
periodically to $\R^n$. For each $h\in\{a,b,c,\sigma,\eta,f,g\}$, set
\[
 h_t^{\mathrm{per}}(x+2\pi k):=h_t(x),
 \qquad x\in[0,2\pi)^n,\quad k\in\mathbb Z^n.
\]
By Du and Liu~\cite[Theorem~1.1]{DuLiu2019}, the extended problem
has a unique quasi-classical solution $v$ on $\R^n$.
Since $v_t(\cdot+2\pi k)$ solves the same problem for every
$k\in\mathbb Z^n$, uniqueness implies that $v$ is periodic.
Thus $v$ defines a quasi-classical solution on $\T^n$. This solution is unique
since the periodic extension of any solution on $\T^n$ must coincide
with $v$.

For general $u_0$, set $w_t=u_t-u_0$. Then $w$ satisfies the same
equation with $w_0=0$ and forcing terms
\[
 \widetilde f_t=f_t+a_t:D^2u_0+b_t\cdot Du_0+c_tu_0
\]
and
\[
 \widetilde g_t=g_t+\sigma_t^\top Du_0+\eta_tu_0.
\]
By Assumption~\ref{assumption:coeff},
$\widetilde f\in C_x^\alpha(Q_T;L_\omega^q)$ and
$\widetilde g\in C_x^{1+\alpha}(Q_T;L_\omega^q)$.
The case of zero initial data gives a unique quasi-classical solution
$w\in C_{x,t}^{2+\alpha,\alpha/2}(Q_T;L_\omega^q)$.
Thus $u_t=w_t+u_0$ is the unique quasi-classical solution
of~\eqref{eq:spde} in the same space.
\end{proof}

\begin{remark}
Lemma~\ref{lem:quasi-classical} remains valid if the logarithmic regularity
condition on $\sigma$ and $\eta$ in Assumption~\ref{assumption:coeff}
is relaxed to
\[
 \|\sigma_t\|_{C^{1+\alpha}}+\|\eta_t\|_{C^{1+\alpha}}\le K
 \qquad\text{for almost every }(\omega,t).
\]
\end{remark}

For $2\le p<\infty$, it follows from the Schauder estimate~\eqref{eq:main}
and Remark~\ref{rem:holder-embedding} that the classical solution in
Theorem~\ref{th:main} is also a quasi-classical solution of~\eqref{eq:spde}.
Conversely, for bounded data, we can start from a
quasi-classical solution and apply the Kolmogorov continuity theorem
to obtain a classical solution by modification.

\begin{lemma}\label{lem:du-liu}
Let $1\le p<\infty$. Under Assumption~\ref{assumption:coeff}, if
$u_0\in L^\infty(\Omega;C^{2+\alpha}(\T^n))$,
$f\in L^\infty\big(\Omega;L^\infty(0,T;C^\alpha(\T^n))\big)$, and
$g\in L^\infty\big(\Omega;L^\infty(0,T;C^{1,\alpha,1/2}(\T^n;\R^m))\big)$,
then \eqref{eq:spde} admits a classical solution $u$ satisfying
\[
 \E\!\left[\sup_{0\le t\le T}\|u_t\|_{C^{2+\alpha/2}}^p\right]<\infty.
\]
\end{lemma}
\begin{proof}
Choose $q>\max\{p,2(n+2)/\alpha\}$. We take predictable representatives
of $f$ and $g$ such that
\[
 \left\{
 \begin{alignedat}{2}
 &\Bigl\|\sup_{0\le t\le T}\|f_t\|_{C^\alpha}\Bigr\|_{L_\omega^\infty}
 &&=\|f\|_{L^\infty(\Omega;L^\infty(0,T;C^\alpha))},\\
 &\Bigl\|\sup_{0\le t\le T}\|g_t\|_{C^{1,\alpha,1/2}}\Bigr\|_{L_\omega^\infty}
 &&=\|g\|_{L^\infty(\Omega;L^\infty(0,T;C^{1,\alpha,1/2}))}.
 \end{alignedat}
 \right.
\]
By the boundedness of the data and the embedding
$C^{1,\alpha,1/2}\hookrightarrow C^{1+\alpha}$, we have
$u_0\in C^{2+\alpha}(\T^n;L_\omega^q)$, $f\in C_x^\alpha(Q_T;L_\omega^q)$,
and $g\in C_x^{1+\alpha}(Q_T;L_\omega^q)$.
Thus Lemma~\ref{lem:quasi-classical} gives a quasi-classical
solution $u\in C_{x,t}^{2+\alpha,\alpha/2}(Q_T;L_\omega^q)$
of~\eqref{eq:spde}.

By~\eqref{eq:integral}, the Burkholder--Davis--Gundy inequality and
the uniform $L_\omega^q$ bounds on $u$, $Du$, $D^2u$, $f$, and $g$, we have
\[
 \|u_t(x)-u_s(y)\|_{L_\omega^q}
 \le C_q\bigl(d(x,y)+|t-s|^{1/2}\bigr).
\]
Since $\alpha/2<\alpha-(n+2)/q$, the Kolmogorov continuity
theorem~\cite[Theorem~1.1]{KratschmerUrusov2023} yields jointly continuous
random fields $\widetilde u$ and $H$ such that, for almost every $\omega$,
$\widetilde u(\omega,\cdot)\in C(Q_T;\R)$ and
$H(\omega,\cdot)=(H^{ij}(\omega,\cdot))_{1\le i,j\le n}\in C(Q_T;\R^{n\times n})$.
For each fixed $(t,x)\in Q_T$,
$(\widetilde u_t(x),H_t(x))=(u_t(x),D^2u_t(x))$ almost surely. Moreover,
\[
 \E\!\left[\sup_{0\le t\le T}\|\widetilde u_t\|_\infty^q
          +\sup_{0\le t\le T}\|H_t\|_{C^{\alpha/2}}^q\right]<\infty.
\]

We claim that $\mathbb P$-a.s.,
\[
 \widetilde u\in C([0,T];C^2)
 \quad\text{and}\quad
 D^2\widetilde u_t(x)=H_t(x),\qquad (t,x)\in Q_T.
\]

Indeed, for each $t\in[0,T]$ and $\xi\in\mathbb Z^n$, integration by
parts in $L_\omega^q$ and Fubini's theorem give, almost surely,
\[
 \widehat{H_t^{ij}}(\xi)=-\xi_i\xi_j\widehat{\widetilde u_t}(\xi).
\]
Since $\mathbb Z^n$ is countable and both sides are continuous in $t$,
this identity holds almost surely
for all $t\in[0,T]$ and $\xi\in\mathbb Z^n$.
Thus, for each $t\in[0,T]$, $\partial_{ij}\widetilde u_t=H_t^{ij}$ in the
sense of distributions for all $1\le i,j\le n$. Since each $H_t^{ij}$
is continuous in $x$, we have $\widetilde u_t\in C^2(\T^n)$ and
$\partial_{ij}\widetilde u_t(x)=H_t^{ij}(x)$ for every $x\in\T^n$. By interpolation,
\[
 \|D\widetilde u_t-D\widetilde u_s\|_\infty
 \le C\|\widetilde u_t-\widetilde u_s\|_\infty^{1/2}
       \|H_t-H_s\|_\infty^{1/2}
 \longrightarrow0\qquad\text{as }s\to t.
\]
This proves the claim.

Combining the claim with the preceding moment estimate, we obtain
\[
 \E\!\left[\sup_{0\le t\le T}\|\widetilde u_t\|_{C^{2+\alpha/2}}^q\right]<\infty.
\]
For each fixed $(t,x)$, the spatial difference quotients converge to
$D\widetilde u_t(x)$ almost surely and to $Du_t(x)$ in $L_\omega^q$.
Thus $D\widetilde u$ is a modification of $Du$, so~\eqref{eq:integral}
holds for $\widetilde u$ at each fixed $x$. Since $q>p$, this proves
that $\widetilde u$ is a classical solution with the desired regularity.
\end{proof}

The following a priori Schauder estimate is the main contribution of this paper.
We defer its proof
to Section~\ref{sec:apriori}, as it relies on the results of
Section~\ref{sec:high-frequency} and Subsection~\ref{sec:localization}.

\begin{proposition}[A priori Schauder estimate]\label{prop:apriori}
Let $1\le p<\infty$. Under Assumption~\ref{assumption:coeff},
suppose that $u_0\in L^p(\Omega;C^{2+\alpha}(\T^n))$,
$f\in L^p\big(\Omega;L^\infty(0,T;C^\alpha(\T^n))\big)$, and
$g\in L^p\big(\Omega;L^\infty(0,T;C^{1,\alpha,1/2}(\T^n;\R^m))\big)$.
If $u$ is a classical solution of \eqref{eq:spde} satisfying
\[
 \E\!\left[\sup_{0\le t\le T}\|u_t\|_{C^{2+\alpha/2}}^p\right]<\infty,
\]
then it holds that
\[
 \E\!\Bigl[\sup_{0\le t\le T}\|u_t\|_{C^{2+\alpha}}^p\Bigr]
 \le C\,\E\!\Bigl[\|u_0\|_{C^{2+\alpha}}^p+
 \ess_{0\le t\le T}\bigl(\|f_t\|_{C^\alpha}^p+
 \|g_t\|_{C^{1,\alpha,1/2}}^p\bigr)\Bigr],
\]
where $C=C(n,m,p,\alpha,\lambda,K,T)$.
\end{proposition}

Once the Schauder estimate is established, Theorem~\ref{th:main}
can be proved by a standard approximation argument.

\begin{proof}[Proof of Theorem~\ref{th:main}]
Fix $1\le p<\infty$. Uniqueness follows by applying
Proposition~\ref{prop:apriori} to the difference of two solutions
satisfying~\eqref{eq:main}. By Proposition~\ref{prop:apriori}, it remains
to prove the existence of a classical solution $u$ to~\eqref{eq:spde}
satisfying
\[
 \E\!\Bigl[\sup_{0\le t\le T}\|u_t\|_{C^{2+\alpha/2}}^p\Bigr]<\infty.
\]
Lemma~\ref{lem:du-liu} provides such a solution for bounded data.
For general data and each integer $N\ge1$, set
\[
 u_0^{(N)}=u_0\mathbf{1}_{\{\|u_0\|_{C^{2+\alpha}}\le N\}},
 \quad
 f_t^{(N)}=f_t\mathbf{1}_{\{\|f_t\|_{C^\alpha}\le N\}},
 \quad
 g_t^{(N)}=g_t\mathbf{1}_{\{\|g_t\|_{C^{1,\alpha,1/2}}\le N\}}.
\]
Both $f^{(N)}$ and $g^{(N)}$ are progressively measurable. By dominated
convergence,
\[
 \E\!\Bigl[\|u_0^{(N)}-u_0\|_{C^{2+\alpha}}^p
 +\ess_{0\le t\le T}\bigl(\|f_t^{(N)}-f_t\|_{C^\alpha}^p
 +\|g_t^{(N)}-g_t\|_{C^{1,\alpha,1/2}}^p\bigr)\Bigr]
 \xrightarrow{N\to\infty}0.
\]

Let $u^{(N)}$ be the classical solution corresponding to the bounded data
$(u_0^{(N)},f^{(N)},g^{(N)})$. Applying Proposition~\ref{prop:apriori} to
$u^{(N)}-u^{(M)}$, we obtain
\begin{align*}
 &\E\!\Bigl[\sup_{0\le t\le T}
       \|u_t^{(N)}-u_t^{(M)}\|_{C^{2+\alpha}}^p\Bigr]\\
 \le{}&C\,\E\!\Bigl[\|u_0^{(N)}-u_0^{(M)}\|_{C^{2+\alpha}}^p\\
 &\qquad+\ess_{0\le t\le T}\bigl(\|f_t^{(N)}-f_t^{(M)}\|_{C^\alpha}^p
       +\|g_t^{(N)}-g_t^{(M)}\|_{C^{1,\alpha,1/2}}^p\bigr)\Bigr]
       \xrightarrow{M,N\to\infty}0.
\end{align*}
By Proposition~\ref{prop:apriori} and the interpolation inequality in
Remark~\ref{rem:time-supremum} with $\beta=\alpha/2$, each $u^{(N)}$
has continuous $C^{2+\alpha/2}$-valued paths.
Since $C^{2+\alpha}\hookrightarrow C^{2+\alpha/2}$, the preceding estimate
shows that $(u^{(N)})$ is Cauchy in
$L^p\bigl(\Omega;C([0,T];C^{2+\alpha/2})\bigr)$.
Let $u$ denote its limit. Fix $x\in\T^n$.
The convergence of \(u^{(N)}\) and \(f^{(N)}\), together with the
boundedness of the coefficients, implies that the drift integrals converge
in \(L^p(\Omega;C([0,T]))\). Applying the Burkholder--Davis--Gundy
inequality and using the convergence of \(g^{(N)}\), we deduce that the
stochastic integrals also converge in \(L^p(\Omega;C([0,T]))\).
Thus $u$ satisfies~\eqref{eq:integral} and is a classical solution
of~\eqref{eq:spde} with the required regularity.
\end{proof}

\subsection{Littlewood--Paley decomposition and spatial H\"older norms}\label{sec:littlewood-paley}

In this paper, we use the classical Littlewood--Paley decomposition
on the torus $\T^n$ (see~\cite[Appendix~A.1]{GIP2015}).
The Littlewood--Paley characterization of the spatial H\"older norm reduces
the proof of the Schauder estimate to obtaining uniform bounds on the
weighted frequency blocks.

For $h\in L^1(\T^n)$, define
\[
 \widehat h(\xi):=\frac{1}{(2\pi)^n}\int_{\T^n}h(x)e^{-\mathrm i\xi\cdot x}\,dx,
 \qquad
 \supp\widehat h:=\{\xi\in\mathbb Z^n:\widehat h(\xi)\ne0\}.
\]

Choose a smooth radial function $\chi\in C_c^\infty(\R^n)$ such that
\[
 \chi(\xi)=
 \begin{cases}
  1, & |\xi|\le1,\\
  0, & |\xi|\ge2.
 \end{cases}
\]
Set $\phi(\xi):=\chi(\xi/2)-\chi(\xi)$. Then
\[
 \chi(\xi)+\sum_{j\ge0}\phi(2^{-j}\xi)=1,\qquad
 \supp\phi\subseteq\{\xi\in\R^n:1\le|\xi|\le4\}.
\]
The cutoffs $\chi$ and $\phi$ are fixed throughout the paper.
Constants may depend on their choice without explicit mention.

We define the frequency blocks $\Delta_j h$, $j\ge-1$, by
\[
 \Delta_{-1}h(x):=\sum_{\xi\in\mathbb Z^n}\chi(\xi)\widehat h(\xi)
                  e^{\mathrm i\xi\cdot x}
\]
and
\[
 \Delta_j h(x):=\sum_{\xi\in\mathbb Z^n}\phi(2^{-j}\xi)\widehat h(\xi)
                e^{\mathrm i\xi\cdot x},\qquad j\ge0.
\]
Each \(\Delta_j h\) is a finite trigonometric polynomial, and
$h=\sum_{j\ge-1}\Delta_j h$ in the sense of distributions.
For $0<r\le1$ and $j\ge0$, set
\[
 \Lambda(r):=\{\xi\in\mathbb Z^n:1/2\le r|\xi|\le8\},\qquad
 \Lambda_j:=\Lambda(2^{-j}).
\]
Then $\supp\widehat{\Delta_j h}\subseteq\{\xi\in\mathbb Z^n:2^j\le|\xi|\le2^{j+2}\}
\subseteq\Lambda_j$. These support inclusions are preserved under
spatial differentiation and translation.

For $\phi$ as above, write
\[
 \check\phi(y)=(2\pi)^{-n}\int_{\R^n}e^{\mathrm i y\cdot\xi}\phi(\xi)\,d\xi
 \qquad\text{and}\qquad
 \check\phi_j(y)=2^{jn}\check\phi(2^jy).
\]
Using the periodic extension of $h$ to $\R^n$, we have
$\Delta_{-1}h=\check\chi*h$ and, for $j\ge0$,
\[
 \Delta_j h(x)=(\check\phi_j*h)(x)
 =\int_{\R^n}\check\phi(y)h(x-2^{-j}y)\,dy.
\]
Since $\phi$ vanishes in a neighborhood of the origin, all moments
of $\check\phi$ vanish. For $k=0,1,2$, the commutator of $D^k\Delta_j$
with multiplication by $g$ is defined by
\[
 [D^k\Delta_j,g]h:=D^k\Delta_j(gh)-gD^k\Delta_j h.
\]
For matrix-valued coefficients, we use the same notation.
For instance, $[\Delta_j,a]:D^2h=\Delta_j(a:D^2h)-a:D^2\Delta_j h$.

For every noninteger $s>0$, the Littlewood--Paley characterization
of the spatial H\"older norm gives
\[
 \|h\|_{C^s}\asymp\|\Delta_{-1}h\|_\infty
             +\sup_{j\ge0}2^{js}\|\Delta_j h\|_\infty.
\]
Here $A\asymp B$ means $C^{-1}B\le A\le CB$ for some $C\ge1$.

By the Cauchy--Schwarz inequality for the low-frequency block,
$\|\Delta_{-1}h\|_\infty\le C\|h\|_{L^2}$. Combining this bound with
$\|h\|_{L^2}\le C\|h\|_{C^{2+\alpha}}$ gives
\[
 \|h\|_{C^{2+\alpha}}\asymp\|h\|_{L^2}
       +\sup_{j\ge0}2^{j(2+\alpha)}\|\Delta_j h\|_\infty.
\]

Applying the characterization of Dom\'inguez and Tikhonov
\cite[(1.2) and Proposition~14.3(ii)]{DT2023} to the periodic extension
of $h$, we obtain, for $\gamma\ge0$,
\begin{equation}\label{eq:log-holder-lp}
 \|h\|_{C^{1,\alpha,\gamma}}
 \asymp \|\Delta_{-1}h\|_\infty
       +\sup_{j\ge0}2^{j(1+\alpha)}(1+j)^\gamma\|\Delta_j h\|_\infty.
\end{equation}

We will frequently use the following classical Bernstein inequalities.

\begin{lemma}[Bernstein inequalities, {\cite[Lemma~2.1]{BCD2011}}]\label{lem:bernstein}
Let $r\in(0,1]$ and $h\in C^\infty(\T^n)$ with
$\supp\widehat h\subseteq\Lambda(r)$. Then
\[
 \|D^kh\|_\infty\asymp r^{-k}\|h\|_\infty,\qquad k=1,2.
\]
\end{lemma}

\section{SPDEs with spatially constant coefficients}\label{sec:high-frequency}

\subsection{Short-time estimates on a single frequency band}\label{sec:constant}

For a fixed $r\in(0,1]$, we consider a solution $v$ to
\begin{equation}\label{eq:frozen}
 dv_t=(a_t:D^2v_t+F_t)\,dt+(\sigma_t^\top Dv_t+G_t)\cdot dW_t,
\end{equation}
where $v$, $F$ and $G$ satisfy
\begin{equation}\label{eq:frozen-single-support}
 \supp\widehat v_t,\quad
 \supp\widehat F_t,\quad
 \supp\widehat G_t\subseteq\Lambda(r),\qquad 0\le t\le T.
\end{equation}

\begin{assumption}\label{assumption:frozen-coeff}
The matrix-valued processes $a:\Omega\times[0,T]\to\R^{n\times n}$
and $\sigma:\Omega\times[0,T]\to\R^{n\times m}$ satisfy
\begin{equation*}
 a_t=a_t^\top,\qquad a_t-\tfrac12\sigma_t\sigma_t^\top\ge\lambda I_n,\qquad
 |a_t|+|\sigma_t|\le K,
\end{equation*}
where $\lambda>0$ and $K<\infty$ are deterministic constants.
\end{assumption}

We first define the stochastic evolution operator $S_{t,s}$ associated with
the homogeneous equation. For $h\in C^\infty(\T^n)$ and $0\le s\le T$, let $v$ solve
\begin{align}\label{eq:frozen-homogeneous}
 \begin{cases}
  dv_t=(a_t:D^2v_t)\,dt+(\sigma_t^\top Dv_t)\cdot dW_t, & s<t\le T,\\
  v_s=h.
 \end{cases}
\end{align}
Set $A_t=a_t-\tfrac12\sigma_t\sigma_t^\top$.
Then $v_t=S_{t,s}h$ has the explicit representation
\begin{equation}\label{eq:frozen-operator}
 (S_{t,s}h)(x)=
 \left(e^{(\int_s^t A_\rho\,d\rho):D^2}h\right)
 \Bigl(x+\int_s^t\sigma_\rho\,dW_\rho\Bigr).
\end{equation}

On the space of smooth functions with Fourier support in $\Lambda(r)$,
$S_{t,s}$ has the inverse
\[
 (S_{t,s}^{-1}h)(x)=
 \left(e^{-(\int_s^t A_\rho\,d\rho):D^2}h\right)
 \Bigl(x-\int_s^t\sigma_\rho\,dW_\rho\Bigr).
\]

\begin{lemma}\label{lem:frozen-operator}
If $\supp\widehat h\subseteq\Lambda(r)$, then $\mathbb{P}$-a.s. for all $0\le s\le t\le T$,
\begin{equation}\label{eq:frozen-decay}
 \begin{dcases}
  \|S_{t,s}h\|_\infty \le Ce^{-c_1(t-s)/r^2}\|h\|_\infty,\\
  \|S_{t,s}^{-1}h\|_\infty \le Ce^{c_2(t-s)/r^2}\|h\|_\infty,
 \end{dcases}
\end{equation}
where $C=C(n,\lambda,K)$ and $c_i=c_i(n,\lambda,K)>0$ for $i=1,2$.
\end{lemma}

\begin{proof}
Choose $\zeta\in C_c^\infty(\R^n)$ such that
\[
 \zeta(\xi)=
 \begin{cases}
  1, & 1/2\le|\xi|\le8,\\
  0, & |\xi|\le1/4\ \text{or}\ |\xi|\ge16.
 \end{cases}
\]
Define the kernels $K_\pm$ by their Fourier transforms
\[
 \widehat K_\pm(\xi)=\zeta(\xi)
 \exp\!\left(\pm r^{-2}\int_s^t\xi^\top A_\rho\xi\,d\rho\right).
\]
Since $\lambda I_n\le A_\rho\le K I_n$, we have for $|\beta|\le n+1$
\[
 \|\partial^\beta\widehat K_-\|_\infty\le Ce^{-c_1(t-s)/r^2}
 \quad\text{and}\quad
 \|\partial^\beta\widehat K_+\|_\infty\le Ce^{c_2(t-s)/r^2}.
\]
As $\supp\widehat K_+,\supp\widehat K_-\subseteq\{\xi:1/4\le|\xi|\le16\}$,
integration by parts and the standard Fourier estimates
(\cite[Chapter~I, Theorem~1.1]{SteinWeiss1971}) give
\[
 |K_-(x)|\le\frac{Ce^{-c_1(t-s)/r^2}}{(1+|x|)^{n+1}}
 \quad\text{and}\quad
 |K_+(x)|\le\frac{Ce^{c_2(t-s)/r^2}}{(1+|x|)^{n+1}}.
\]

By translation invariance of the $L^\infty$ norm, we have
\[
 \|S_{t,s}h\|_\infty
 =\sup_{x\in\T^n}\left|
   \left(e^{(\int_s^t A_\rho\,d\rho):D^2}h\right)
   \Bigl(x+\int_s^t\sigma_\rho\,dW_\rho\Bigr)\right|
 =\left\|e^{(\int_s^t A_\rho\,d\rho):D^2}h\right\|_\infty.
\]
It follows from the convolution representation and Young's inequality that
\[
 \|S_{t,s}h\|_\infty
 =\left\|\bigl(r^{-n}K_-(\cdot/r)\bigr)*h\right\|_\infty
 \le\|K_-\|_{L^1(\R^n)}\|h\|_\infty.
\]
Similarly,
\[
 \|S_{t,s}^{-1}h\|_\infty
 =\left\|\bigl(r^{-n}K_+(\cdot/r)\bigr)*h\right\|_\infty
 \le\|K_+\|_{L^1(\R^n)}\|h\|_\infty.
\]
The bounds on $K_\pm$ now yield \eqref{eq:frozen-decay}.
\end{proof}

Since $\supp\widehat G_\rho\subseteq\Lambda(r)$, for each fixed $s\in[0,T]$ we can define
\begin{equation}\label{eq:frozen-martingale}
 M_t(v):=\int_s^t S_{\rho,s}^{-1}G_\rho\cdot dW_\rho,\qquad t\in[s,T].
\end{equation}
It is clear that $M_t(v)$ is a continuous local martingale with
$\supp\widehat{M_t(v)}\subset\Lambda(r)$.
Its quadratic variation satisfies
\[
 \sup_{x\in\T^n}\langle M(v)(x)\rangle_t
 \le\int_s^t\|S_{\rho,s}^{-1}G_\rho\|_\infty^2\,d\rho.
\]
By Lemma~\ref{lem:frozen-operator}, we obtain the following estimate.

\begin{lemma}\label{lem:frozen-variation}
Let $L\ge1$ and $0\le s<t\le T\wedge(s+Lr^2)$. Then $\mathbb{P}$-a.s.,
\begin{equation}\label{eq:frozen-variation}
 \sup_{x\in\T^n}\langle M(v)(x)\rangle_t^{1/2}
 \le C_Lr\ess_{\rho\in[s,t]}\|G_\rho\|_\infty,
\end{equation}
where $C_L=C(n,m,K,L)$.
\end{lemma}

By the variation-of-constants formula (see \cite[Theorem~2, (12)--(14)]{Jacod1982}),
the solution to \eqref{eq:frozen} has the explicit representation
\begin{equation}\label{eq:frozen-formula}
 v_t=S_{t,s}v_s+\int_s^t S_{t,\rho}
 \big(F_\rho-\sum_{\ell=1}^m\sigma_\rho^\ell\cdot DG_\rho^\ell\big)\,d\rho
 +S_{t,s}M_t(v).
\end{equation}
Since $S_{t,s}S_{\rho,s}^{-1}=S_{t,\rho}$, the last term
can formally be written as a stochastic convolution
\[
 S_{t,s}M_t(v)=\int_s^t S_{t,\rho}G_\rho\cdot dW_\rho,\qquad t\in[s,T].
\]
For fixed $t$, however, $S_{t,\rho}$ need not be $\F_\rho$-measurable,
so the right-hand side may fail to define an It\^o integral.
We therefore retain the form $S_{t,s}M_t(v)$.

\begin{lemma}\label{lem:frozen}
Let $L\ge1$ and $0\le s<t\le T\wedge(s+Lr^2)$.
Then $\mathbb{P}$-a.s. for all $\tau\in[s,t]$,
\begin{equation}\label{eq:frozen-short}
 \begin{aligned}
 \|v_\tau\|_\infty
 &\le Ce^{-c(\tau-s)/r^2}\|v_s\|_\infty+\|M_\tau(v)\|_\infty\\
 &\quad+C_L\left(r^2\ess_{\rho\in[s,t]}\|F_\rho\|_\infty
           +r\ess_{\rho\in[s,t]}\|G_\rho\|_\infty\right),
 \end{aligned}
\end{equation}
where $c=c(n,m,\lambda,K)>0$, $C=C(n,m,\lambda,K)$ and $C_L=C(n,m,K,L)$.
\end{lemma}

\begin{proof}
By Lemma~\ref{lem:frozen-operator} and the explicit formula \eqref{eq:frozen-formula},
we have
\[
 \|v_\tau\|_\infty\le Ce^{-c(\tau-s)/r^2}\|v_s\|_\infty
 +\|M_\tau(v)\|_\infty
 +\int_s^t\Bigl\|F_\rho-{\textstyle\sum_{\ell=1}^m}
 \sigma_\rho^\ell\cdot DG_\rho^\ell\Bigr\|_\infty\,d\rho,
\]
where we used the $L^\infty$-contractivity of $S_{\tau,\rho}$ for
$s\le\rho\le\tau$.
By the boundedness of $\sigma$,
\begin{align*}
 \int_s^t\Bigl\|F_\rho-\sum_{\ell=1}^m
      \sigma_\rho^\ell\cdot DG_\rho^\ell\Bigr\|_\infty\,d\rho
 &\le C\int_s^t\bigl(\|F_\rho\|_\infty+\|DG_\rho\|_\infty\bigr)\,d\rho\\
 &\le C(t-s)\ess_{\rho\in[s,t]}
      \bigl(\|F_\rho\|_\infty+\|DG_\rho\|_\infty\bigr).
\end{align*}
Since $\supp\widehat G_\rho\subseteq\Lambda(r)$, Lemma~\ref{lem:bernstein} gives
\[
 \|DG_\rho\|_\infty\le Cr^{-1}\|G_\rho\|_\infty.
\]
Combining these estimates with $t-s\le Lr^2$, we prove the final estimate.
\end{proof}

\subsection{A maximal estimate across frequency bands}\label{sec:frozen-max}

For each $j\ge0$, we consider a family of solutions
$(v^{i,j})_{1\le i\le N_j}$ to
\begin{equation}\label{eq:frozen-block}
 dv_t^{i,j}=(a_t^{i,j}:D^2v_t^{i,j}+F_t^{i,j})\,dt
       +\bigl((\sigma_t^{i,j})^\top Dv_t^{i,j}+G_t^{i,j}\bigr)\cdot dW_t,
 \qquad 1\le i\le N_j,
\end{equation}
where the families $v:=(v^{i,j})$, $F:=(F^{i,j})$ and $G:=(G^{i,j})$
satisfy
\begin{equation}\label{eq:frozen-support}
 \supp\widehat v_t^{i,j},\quad
 \supp\widehat F_t^{i,j},\quad
 \supp\widehat G_t^{i,j}\subseteq\Lambda_j,\qquad 0\le t\le T.
\end{equation}

\begin{assumption}\label{assumption:frozen-coeff-uniform}
The matrix-valued processes $a^{i,j}:\Omega\times[0,T]\to\R^{n\times n}$
and $\sigma^{i,j}:\Omega\times[0,T]\to\R^{n\times m}$ satisfy
\begin{equation*}
 a_t^{i,j}=(a_t^{i,j})^\top,\qquad
 a_t^{i,j}-\tfrac12\sigma_t^{i,j}(\sigma_t^{i,j})^\top\ge\lambda I_n,\qquad
 |a_t^{i,j}|+|\sigma_t^{i,j}|\le K,
\end{equation*}
where the constants $\lambda>0$ and $K<\infty$ are independent of $i$ and $j$.
\end{assumption}

For $s,\gamma\in\R$ and a family
$h=(h^{i,j})_{j\ge0,\,1\le i\le N_j}$, define the norm
\[
 \|h\|_{\mathcal C^{s,\gamma}}
 :=\sup_{j\ge0}2^{js}(1+j)^\gamma
   \max_{1\le i\le N_j}\|h^{i,j}\|_\infty,
 \qquad \mathcal C^s:=\mathcal C^{s,0}.
\]
For a sequence $(\Delta_j u)_{j\ge0}$, we take $N_j=1$ and
$h^{1,j}=\Delta_j u$.
This norm generalizes the high-frequency part of the Littlewood--Paley
characterization of $C^{1,\alpha,\gamma}$ in~\eqref{eq:log-holder-lp}
to families of frequency blocks.

We have the following crucial estimate for $\|v_t\|_{\mathcal C^{2+\alpha}}$ that holds uniformly in time.

\begin{proposition}\label{prop:frozen}
Under Assumption~\ref{assumption:frozen-coeff-uniform}, suppose that
$v=(v^{i,j})_{j\ge0,\,1\le i\le N_j}$ solves \eqref{eq:frozen-block}
on $[0,T]$ with $N_j\le C_n2^{jn/2}$ and that \eqref{eq:frozen-support} holds.
Let $1\le p<\infty$ and $\alpha\in(0,1)$.
If $v_0\in L^p(\Omega;\mathcal C^{2+\alpha})$,
$F\in L^p\big(\Omega;L^\infty(0,T;\mathcal C^\alpha)\big)$, and
$G\in L^p\big(\Omega;L^\infty(0,T;\mathcal C^{1+\alpha,1/2})\big)$,
then there exists a constant $C=C(n,m,p,\alpha,\lambda,K,T)$ such that
\begin{equation}\label{eq:frozen-estimate}
 \E\!\left[\sup_{0\le t\le T}\|v_t\|_{\mathcal C^{2+\alpha}}^p\right]
 \le C\,\E\!\left[\|v_0\|_{\mathcal C^{2+\alpha}}^p
 +\ess_{0\le t\le T}
 \left(\|F_t\|_{\mathcal C^\alpha}^p
 +\|G_t\|_{\mathcal C^{1+\alpha,1/2}}^p\right)\right].
\end{equation}
\end{proposition}

To prove Proposition~\ref{prop:frozen}, we first discretize $\T^n$
by a uniform grid. For each $j\ge0$, set $m_j=64n\,2^j$ and define
\[
 \Gamma_j:=\bigl\{x_j^{(i)}:i\in\{0,\ldots,m_j-1\}^n\bigr\},
 \qquad x_j^{(i)}:=\frac{2\pi}{m_j}(i_1,\ldots,i_n).
\]
The number of grid points is $|\Gamma_j|=m_j^n\le C_n2^{jn}$.
The following lemma allows us to control the spatial supremum of the
martingale terms in~\eqref{eq:frozen-block} by their maximum over $\Gamma_j$.

\begin{lemma}[Spatial discretization]\label{lem:grid}
For every $h\in C^\infty(\T^n)$ with $\supp\widehat h\subseteq\Lambda_j$,
we have
\[
 \|h\|_\infty\le 2\max_{x\in\Gamma_j}|h(x)|.
\]
\end{lemma}
\begin{proof}
For each $x\in\T^n$, there exists $x_j^{(i)}\in\Gamma_j$ such that
\[
 d(x,x_j^{(i)})=\min_{k\in\mathbb Z^n}|x-x_j^{(i)}+2\pi k|
 \le\frac{\pi\sqrt n}{m_j}.
\]
Hence, by the mean value theorem,
\[
 \|h\|_\infty
 \le \max_{x\in\Gamma_j}|h(x)|+\frac{\pi\sqrt n}{m_j}\|Dh\|_\infty.
\]
Applying Bernstein's inequality~\cite[Theorem~1.1]{QZ2019} in each coordinate
gives $\|Dh\|_\infty\le\sqrt n\,2^{j+3}\|h\|_\infty$.
The result follows since $8\pi n\,2^j/m_j=\pi/8<1/2$.
\end{proof}

To obtain a uniform bound for the finite family of martingales at each
frequency level, we use the following maximal inequality.

\begin{lemma}[Maximal inequality by frequency level]\label{lem:level-max}
Let $1\le p<\infty$. Suppose that for each $j\ge0$ there exists a
nonempty finite set $E_j$ such that $|E_j|\le C_0 2^{dj}$, with
constants $C_0\ge1$ and $d>0$ independent of $j$.
For $j\ge0$ and $i\in E_j$, define
\[
 M_t^{i,j}:=\int_0^t g^{i,j}(s)\cdot dW_s,\qquad 0\le t\le T,
\]
where $g^{i,j}$ is an $\R^m$-valued process satisfying
\[
 \int_0^T|g^{i,j}(s)|^2\,ds<\infty\qquad\mathbb P\text{-a.s.}
\]
Then
\[
 \E\!\left[\sup_{j\ge0}\max_{i\in E_j}\sup_{0\le t\le T}|M_t^{i,j}|^p\right]
 \le C\,\E\!\left[\sup_{j\ge0}(1+j)^{p/2}
           \max_{i\in E_j}\langle M^{i,j}\rangle_T^{p/2}\right],
\]
where $C=C(p,d,C_0)$.
\end{lemma}
\begin{proof}
We recall the following maximal inequality of Cox and van Winden~\cite[Theorem~3.1]{CoxVanWinden}.
Let $(Z_\nu)_{\nu\ge1}$ be a sequence of continuous local martingales
defined by
\[
 Z_\nu(t):=\int_0^t g_\nu(s)\cdot dW_s,\qquad 0\le t\le T,
\]
where each $g_\nu$ is an $\R^m$-valued process such that
\[
 \langle Z_\nu\rangle_T=\int_0^T|g_\nu(s)|^2\,ds<\infty
 \qquad\text{almost surely}.
\]
Then it holds that
\begin{equation}\label{eq:cox-van-winden}
 \left\|\sup_{\nu\ge1}\sup_{0\le t\le T}|Z_\nu(t)|\right\|_{L^p(\Omega)}
 \le 10\left\|\sup_{\nu\ge1}\sqrt{p+\log\nu}\,
       \langle Z_\nu\rangle_T^{1/2}\right\|_{L^p(\Omega)}.
\end{equation}

For each $j\ge0$, fix an enumeration $E_j=\{i_1,\ldots,i_{|E_j|}\}$
and set
\[
 Z_\nu:=M^{i_k,j},\qquad
 \nu=\sum_{\ell=0}^{j-1}|E_\ell|+k,
 \qquad 1\le k\le |E_j|.
\]
Then
\[
 \nu\le\sum_{\ell=0}^j|E_\ell|\le\frac{C_0}{1-2^{-d}}\,2^{dj},
 \qquad
 \sqrt{p+\log\nu}\le C(p,d,C_0)\sqrt{1+j}.
\]
The result then follows by a direct application of~\eqref{eq:cox-van-winden}.
\end{proof}

We now prove Proposition~\ref{prop:frozen} by combining the short-time
estimates with Lemmas~\ref{lem:grid} and~\ref{lem:level-max}.

\begin{proof}[Proof of Proposition~\ref{prop:frozen}]
For $L\ge1$, set $h_j=L2^{-2j}$ and define the intervals
\[
 I_{j,k}=[kh_j,(k+1)h_j\wedge T],\qquad
 k=0,1,\ldots,\lceil T/h_j\rceil-1.
\]
Applying Lemma~\ref{lem:frozen} to $v^{i,j}$ on each $I_{j,k}$ with
$r=2^{-j}$ and $s=kh_j$, we obtain for all $\tau\in I_{j,k}$
\[
 \begin{aligned}
 \|v_\tau^{i,j}\|_\infty
 &\le Ce^{-c2^{2j}(\tau-kh_j)}\|v_{kh_j}^{i,j}\|_\infty
      +\|M_{k,\tau}(v^{i,j})\|_\infty\\
 &\quad+C_L\left(2^{-2j}\ess_{\rho\in I_{j,k}}\|F_\rho^{i,j}\|_\infty
          +2^{-j}\ess_{\rho\in I_{j,k}}\|G_\rho^{i,j}\|_\infty\right),
 \end{aligned}
\]
where
\[
 M_{k,\tau}(v^{i,j})
 :=\int_{kh_j}^{\tau}\bigl(S_{\rho,kh_j}^{i,j}\bigr)^{-1}
 G_\rho^{i,j}\cdot dW_\rho,\qquad \tau\in I_{j,k}.
\]
Fix $L$ so that $Ce^{-cL}\le1/2$.
At each right endpoint $\tau=(k+1)h_j\le T$, we have
\[
 \begin{aligned}
 \|v_{(k+1)h_j}^{i,j}\|_\infty
 &\le \tfrac12\|v_{kh_j}^{i,j}\|_\infty
      +\|M_{k,(k+1)h_j}(v^{i,j})\|_\infty\\
 &\quad+C_L\left(2^{-2j}\ess_{\rho\in I_{j,k}}\|F_\rho^{i,j}\|_\infty
          +2^{-j}\ess_{\rho\in I_{j,k}}\|G_\rho^{i,j}\|_\infty\right).
 \end{aligned}
\]
For $1\le k\le\lfloor T/h_j\rfloor$, iteration gives
\[
 \begin{aligned}
 \|v_{kh_j}^{i,j}\|_\infty
 &\le 2^{-k}\|v_0^{i,j}\|_\infty
     +2\max_{0\le\ell<k}\|M_{\ell,(\ell+1)h_j}(v^{i,j})\|_\infty\\
 &\quad+2C_L\left(2^{-2j}\ess_{0\le t\le T}\|F_t^{i,j}\|_\infty
          +2^{-j}\ess_{0\le t\le T}\|G_t^{i,j}\|_\infty\right).
 \end{aligned}
\]
Combining this bound with \eqref{eq:frozen-short} on each $I_{j,k}$
and taking the maximum over $k$, we obtain
\begin{equation}\label{eq:frozen-path}
 \begin{aligned}
 \sup_{0\le t\le T}\|v_t^{i,j}\|_\infty
 \le C\bigg(&\|v_0^{i,j}\|_\infty
 +2^{-2j}\ess_{0\le t\le T}\|F_t^{i,j}\|_\infty
 +2^{-j}\ess_{0\le t\le T}\|G_t^{i,j}\|_\infty\\
 &+\max_k\sup_{t\in I_{j,k}}\|M_{k,t}(v^{i,j})\|_\infty\bigg).
 \end{aligned}
\end{equation}

To apply Lemma~\ref{lem:level-max}, we extend each martingale
$M_{k,\cdot}(v^{i,j})$ to $[0,T]$ by setting
\[
 \overline{M}_{k,t}(v^{i,j}):=
 \begin{cases}
  0, & 0\le t<kh_j,\\
  M_{k,t}(v^{i,j}), & t\in I_{j,k},\\
  M_{k,(k+1)h_j\wedge T}(v^{i,j}), & (k+1)h_j\wedge T<t\le T.
 \end{cases}
\]
Since $\overline M_{k,t}(v^{i,j})$ has Fourier support in $\Lambda_j$,
Lemma~\ref{lem:grid} gives
\[
 \|\overline M_{k,t}(v^{i,j})\|_\infty
 \le 2\max_{x\in\Gamma_j}|\overline M_{k,t}(v^{i,j})(x)|,
 \qquad |\Gamma_j|\le C_n2^{jn}.
\]
For each $j\ge0$, let
\[
 E_j=\bigl\{(i,k,x): 1\le i\le N_j,\ 0\le k<\lceil T/h_j\rceil
       \text{ and } x\in\Gamma_j\bigr\}.
\]
Since $N_j\le C_n2^{jn/2}$ and $h_j=L2^{-2j}$ with $L\ge1$,
\[
 |E_j|=N_j\lceil T/h_j\rceil\,|\Gamma_j|
 \le C_{n,T}2^{(3n/2+2)j}.
\]
For each $(i,k,x)\in E_j$, Lemma~\ref{lem:frozen-variation} gives
\[
 \big\langle 2^{j(2+\alpha)}\overline M_k(v^{i,j})(x)\big\rangle_T^{1/2}
 \le C2^{j(1+\alpha)}\ess_{0\le t\le T}\|G_t^{i,j}\|_\infty.
\]
Applying Lemma~\ref{lem:level-max} to these scalar martingales
with $d=3n/2+2$ and using the grid estimate, we obtain
\begin{align}
 &\E\!\left[\sup_{j\ge0}2^{jp(2+\alpha)}\max_{i,k}
      \sup_{t\in I_{j,k}}\|M_{k,t}(v^{i,j})\|_\infty^p\right]\notag\\
 \leq & C\,\E\!\left[\sup_{j\ge0}2^{jp(1+\alpha)}(1+j)^{p/2}
      \max_i\ess_{0\le t\le T}\|G_t^{i,j}\|_\infty^p\right]\notag\\
 = & C\,\E\!\left[\ess_{0\le t\le T}
      \|G_t\|_{\mathcal C^{1+\alpha,1/2}}^p\right].\label{eq:frozen-max}
\end{align}
Finally, we multiply \eqref{eq:frozen-path} by $2^{j(2+\alpha)}$, take the
supremum over $i,j$ and use \eqref{eq:frozen-max} to obtain \eqref{eq:frozen-estimate}.
\end{proof}

\begin{remark}\label{rem:compactness}
The compactness of $\T^n$ is essential in the proof of
Proposition~\ref{prop:frozen}. Indeed, at each frequency level $j$,
both the number of grid points and the number of localization centers
are finite and grow at most exponentially in $j$. This allows us to
apply Lemma~\ref{lem:level-max} to obtain a uniform estimate over
space, time and frequency.
\end{remark}

\section{Schauder estimates for variable coefficients}\label{sec:solvability}

To prove the Schauder estimate, we localize the solution on balls of
radius $2^{-j/2}$ before taking the $j$th frequency block.
For each $j\ge0$, choose $x_1,\ldots,x_{N_j}\in\T^n$ such that
\[
 \T^n=\bigcup_{i=1}^{N_j}B_{2^{-j/2}}(x_i),\qquad N_j\le C_n2^{jn/2}.
\]
For each $1\le i\le N_j$, choose a cutoff function
$\theta_{i,j}\in C_c^\infty(B_{2^{1-j/2}}(x_i))$ such that
\[
 0\le\theta_{i,j}\le1,\qquad
 \theta_{i,j}=1\ \text{on }B_{2^{-j/2}}(x_i),\qquad
 \|D^k\theta_{i,j}\|_\infty\le C_{n,k}2^{jk/2},\quad k\ge1.
\]

Let $1\le p<\infty$ and suppose that
$u\in L^p\big(\Omega;L^\infty(0,T;C^{2+\alpha/2}(\T^n))\big)$
is a classical solution of the linear SPDE~\eqref{eq:spde}.
We now freeze the coefficients of \eqref{eq:spde} at $x_i$.
For $1\le i\le N_j$, define
\[
 v_t^{i,j}:=\Delta_j(\theta_{i,j}u_t),\qquad
 a_t^{i,j}:=a_t(x_i),\qquad
 \sigma_t^{i,j}:=\sigma_t(x_i).
\]
By Assumption~\ref{assumption:coeff}, we have for all $i$ and $j$
\[
 \begin{gathered}
 a_t^{i,j}=(a_t^{i,j})^\top,\qquad
 a_t^{i,j}-\tfrac12\sigma_t^{i,j}(\sigma_t^{i,j})^\top\ge\lambda I_n,\\
 |a_t^{i,j}|+|\sigma_t^{i,j}|
 \le \|a_t\|_{C^\alpha}+\|\sigma_t\|_{C^1}\le K.
 \end{gathered}
\]
Thus the frozen coefficients satisfy Assumption~\ref{assumption:frozen-coeff-uniform}.
For $f$ and $g$ as in Theorem~\ref{th:main}, the drift is almost surely
integrable on $[0,T]\times\T^n$. Since $u$ has continuous $C^2$-valued
paths, we also have, almost surely,
\[
 \int_0^T\|\sigma_t^\top Du_t+\eta_tu_t+g_t\|_\infty^2\,dt
 \le CT\sup_{0\le t\le T}\|u_t\|_{C^2}^2
      +2\int_0^T\|g_t\|_\infty^2\,dt<\infty.
\]
Thus stochastic Fubini~\cite[Lemma~2.7]{Krylov2011} allows us to
apply $\Delta_j$ to equation~\eqref{eq:spde} localized by $\theta_{i,j}$.
The family $v=(v^{i,j})$ solves~\eqref{eq:frozen-block} with
\begin{equation}\label{eq:sources}
 \left\{
 \begin{aligned}
 &F_t^{i,j}=\Delta_j\bigl(\theta_{i,j}(a_t:D^2u_t+b_t\cdot Du_t+c_tu_t+f_t)\bigr)
      -a_t^{i,j}:D^2v_t^{i,j},\\
 &G_t^{i,j}=\Delta_j\bigl(\theta_{i,j}(\sigma_t^\top Du_t+\eta_tu_t+g_t)\bigr)
      -(\sigma_t^{i,j})^\top Dv_t^{i,j}.
 \end{aligned}
 \right.
\end{equation}
In particular,
\[
 \supp\widehat v_t^{i,j},\quad
 \supp\widehat F_t^{i,j},\quad
 \supp\widehat G_t^{i,j}\subseteq\Lambda_j.
\]

\subsection{Localization and product estimates}\label{sec:localization}

In this subsection, we prove three lemmas on frequency blocks that will
be used to derive the Schauder estimate.
We first estimate the commutator of $D^k\Delta_j$ with
localization by $\theta_{i,j}$.

\begin{lemma}[Localization of a frequency block]\label{lem:local}
Let $\beta\in(0,1)$ and $h\in C^s(\T^n)$ with
$s\in\{\beta,1+\beta,2+\beta\}$. Then
\begin{equation}\label{eq:local}
 \|[D^k\Delta_j,\theta_{i,j}]h\|_\infty
 \le C2^{-j(s-k+1/2)}\|h\|_{C^s}
\end{equation}
for every integer $k$ with $0\le k<s$.
In particular, for $h\in C^{2+\beta}(\T^n)$,
\begin{equation}\label{eq:local-global}
 \left|\|\Delta_j h\|_\infty
 -\max_{1\le i\le N_j}\|\Delta_j(\theta_{i,j}h)\|_\infty\right|
 \le C2^{-j(5/2+\beta)}\|h\|_{C^{2+\beta}},
\end{equation}
where $C=C(n,\beta)$.
\end{lemma}
\begin{proof}
Write $\theta=\theta_{i,j}$. By the definition of $\Delta_j$,
\[
 [D^k\Delta_j,\theta]h(x)
 =2^{jk}\int_{\R^n}D^k\check\phi(y)
 \bigl(\theta(x-2^{-j}y)-\theta(x)\bigr)h(x-2^{-j}y)\,dy.
\]
For each $x\in\T^n$, let $Q_x$ and $P_x$ denote the Taylor polynomials
of $h(x-y)$ and $\theta(x-y)-\theta(x)$ at $y=0$, of orders
$\lfloor s\rfloor$ and $6$, respectively. Explicitly, for $y\in\R^n$,
\[
 Q_x(y)=
 \begin{cases}
  h(x), & s=\beta,\\
  h(x)-Dh(x)\cdot y, & s=1+\beta,\\
  h(x)-Dh(x)\cdot y+\tfrac12 y^\top D^2h(x)y, & s=2+\beta,
 \end{cases}
\]
and
\[
 P_x(y)=\sum_{\ell=1}^6\frac{(-1)^\ell}{\ell!}
          (y\cdot D)^\ell\theta(x).
\]

Since $\phi$ vanishes near the origin, we have, for all multi-indices
$\nu$ and $\gamma$,
\[
 \int_{\R^n}y^\nu D^\gamma\check\phi(y)\,dy
 =\mathrm{i}^{|\nu|}\left.
   \partial_\xi^\nu\bigl[(\mathrm{i}\xi)^\gamma\phi(\xi)\bigr]
   \right|_{\xi=0}=0.
\]
As $P_x(2^{-j}y)Q_x(2^{-j}y)$ is a polynomial in $y$, we have
\[
 \int_{\R^n}D^k\check\phi(y)P_x(2^{-j}y)Q_x(2^{-j}y)\,dy=0.
\]
It follows that
\begin{align*}
 &[D^k\Delta_j,\theta]h(x)\\
 ={}&2^{jk}\int_{\R^n}D^k\check\phi(y)
 \bigl(\theta(x-2^{-j}y)-\theta(x)\bigr)
 \bigl(h(x-2^{-j}y)-Q_x(2^{-j}y)\bigr)\,dy\\
 &+2^{jk}\int_{\R^n}D^k\check\phi(y)
 \bigl(\theta(x-2^{-j}y)-\theta(x)-P_x(2^{-j}y)\bigr)Q_x(2^{-j}y)\,dy.
\end{align*}
By Taylor's formula and the bounds on the derivatives of $\theta$, we have
\[
 \left\{
 \begin{aligned}
 &|h(x-y)-Q_x(y)|\le C|y|^s\|h\|_{C^s},\\
 &|\theta(x-y)-\theta(x)|\le \|D\theta\|_\infty|y|
     \le C2^{j/2}|y|,\\
 &|\theta(x-y)-\theta(x)-P_x(y)|\le C\|D^7\theta\|_\infty|y|^7
     \le C2^{7j/2}|y|^7,\\
 &|Q_x(y)|\le C(1+|y|^2)\|h\|_{C^s}.
 \end{aligned}
 \right.
\]
Applying these bounds at $2^{-j}y$, we obtain
\begin{align*}
 &\|[D^k\Delta_j,\theta]h\|_\infty\\
 \le{}&C2^{jk}\|h\|_{C^s}\int_{\R^n}|D^k\check\phi(y)|
 \left(2^{-j(s+1/2)}|y|^{s+1}
       +2^{-7j/2}|y|^7(1+|y|^2)\right)\,dy\\
 \le{}&C2^{jk}\bigl(2^{-j(s+1/2)}+2^{-7j/2}\bigr)\|h\|_{C^s}
 \le C2^{-j(s-k+1/2)}\|h\|_{C^s}.
\end{align*}
Finally, since
\[
 \max_i\|\theta_{i,j}\Delta_j h\|_\infty=\|\Delta_j h\|_\infty,
\]
the reverse triangle inequality and \eqref{eq:local} with $s=2+\beta$
and $k=0$ give \eqref{eq:local-global}.
\end{proof}

We next show that the localized frequency blocks, together with the
$L^2$ norm, characterize the spatial H\"older norm.

\begin{lemma}[Localization of the spatial H\"older norm]\label{lem:local-norm}
Let $u\in C^{2+\alpha/2}(\T^n)$. Then $u\in C^{2+\alpha}(\T^n)$ if and
only if $(\Delta_j(\theta_{i,j}u))_{i,j}\in\mathcal C^{2+\alpha}$.
In this case,
\begin{equation}\label{eq:reconstruction}
 \|u\|_{C^{2+\alpha}}
 \asymp \|u\|_{L^2}
       +\bigl\|(\Delta_j(\theta_{i,j}u))_{i,j}\bigr\|_{\mathcal C^{2+\alpha}}.
\end{equation}
\end{lemma}
\begin{proof}
Using Lemma~\ref{lem:local} with $\beta=\alpha/2$, we obtain
\[
 2^{j(2+\alpha)}
 \left|\|\Delta_j u\|_\infty-\max_{1\le i\le N_j}
       \|\Delta_j(\theta_{i,j}u)\|_\infty\right|
 \le C2^{-j(1-\alpha)/2}\|u\|_{C^{2+\alpha/2}}.
\]
Taking the supremum over $j\ge0$ and using the Littlewood--Paley
characterization of $C^{2+\alpha}$, we obtain the first assertion.
For $u\in C^{2+\alpha}$, the same estimate gives
\[
 \|u\|_{L^2}+\bigl\|(\Delta_j(\theta_{i,j}u))_{i,j}\bigr\|_{\mathcal C^{2+\alpha}}
 \le C\|u\|_{C^{2+\alpha}}.
\]
Conversely, using Lemma~\ref{lem:local} and
$\|\Delta_{-1}u\|_\infty\le C\|u\|_{L^2}$, we obtain
\[
 \|u\|_{C^{2+\alpha}}
 \le C\Bigl(\|u\|_{L^2}
      +\bigl\|(\Delta_j(\theta_{i,j}u))_{i,j}\bigr\|_{\mathcal C^{2+\alpha}}
      +\|u\|_{C^{2+\alpha/2}}\Bigr).
\]
By interpolation,
\[
 \|u\|_{C^{2+\alpha/2}}
 \le\varepsilon\|u\|_{C^{2+\alpha}}+C_\varepsilon\|u\|_{L^2}.
\]
Choosing $\varepsilon$ sufficiently small, we complete the proof.
\end{proof}

Finally, we show that the logarithmic condition in \eqref{eq:coeff}
yields an additional decay factor of $(1+j)^{-1/2}$ in the commutator
and product estimates at frequency $2^j$.

\begin{lemma}[Frequency block estimates for products]\label{lem:log-product}
Let $h\in C^{1,\alpha,1/2}(\T^n)$ with $\|h\|_{C^{1,\alpha,1/2}}\le K$.
Then the following estimates hold for all $j\ge0$, with $C=C(n,\alpha,K)$.
\begin{enumerate}
 \renewcommand{\labelenumi}{\textup{(\roman{enumi})}}
 \item For every $w\in C^1(\T^n)$,
 \[
  \|[\Delta_j,h]w\|_\infty
  \le C\,\frac{2^{-j(1+\alpha)}}{\sqrt{1+j}}\,\|w\|_{C^1}.
 \]
 In particular, $\|\Delta_j h\|_\infty\le C\,2^{-j(1+\alpha)}(1+j)^{-1/2}$.
 \item For every $w\in C^2(\T^n)$,
 \[
  \|\Delta_j(hw)\|_\infty
  \le C\,\frac{2^{-j(1+\alpha)}}{\sqrt{1+j}}\,\|w\|_{C^2}.
 \]
\end{enumerate}
\end{lemma}
\begin{proof}
\textup{(i)} By~\eqref{eq:log-holder-lp} with $\gamma=1/2$, we have
\[
 \|\Delta_j h\|_\infty
 \le C\frac{2^{-j(1+\alpha)}}{\sqrt{1+j}}\,\|h\|_{C^{1,\alpha,1/2}}
 \le C\frac{2^{-j(1+\alpha)}}{\sqrt{1+j}}.
\]

For $w\in C^1(\T^n)$, the vanishing zeroth moment of $\check\phi$ gives
\[
 [\Delta_j,h]w(x)-w(x)\Delta_j h(x)
 =\int_{\R^n}\check\phi(y)
 \bigl(h(x-2^{-j}y)-h(x)\bigr)\bigl(w(x-2^{-j}y)-w(x)\bigr)\,dy.
\]
By the mean value theorem,
\[
 \|[\Delta_j,h]w\|_\infty
 \le \|w\|_\infty\|\Delta_j h\|_\infty+C2^{-2j}\|Dh\|_\infty\|Dw\|_\infty
 \le C\,\frac{2^{-j(1+\alpha)}}{\sqrt{1+j}}\,\|w\|_{C^1}.
\]
\textup{(ii)} By (i), for $w\in C^2(\T^n)$, we have
\begin{align*}
 \|\Delta_j(hw)\|_\infty
 &\le \|[\Delta_j,h]w\|_\infty+\|h\|_\infty\|\Delta_j w\|_\infty\\
 &\le C\,\frac{2^{-j(1+\alpha)}}{\sqrt{1+j}}\,\|w\|_{C^1}
       +K\|\Delta_j w\|_\infty.
\end{align*}
The desired estimate follows from the lower bound in Lemma~\ref{lem:bernstein}
and the uniform boundedness of $\Delta_j$ on $L^\infty$, which give
\[
 \|\Delta_j w\|_\infty
 \le C2^{-2j}\|D^2\Delta_j w\|_\infty
 \le C2^{-2j}\|w\|_{C^2}
 \le C\,\frac{2^{-j(1+\alpha)}}{\sqrt{1+j}}\,\|w\|_{C^2}.
\]
\end{proof}

\subsection{A priori Schauder estimate}\label{sec:apriori}

We first give upper bounds for the forcing terms in \eqref{eq:sources}
in the norms of Proposition~\ref{prop:frozen}.

\begin{lemma}[Estimates for the localized forcing terms]\label{lem:forcing}
Let $1\le p<\infty$.
Under Assumption~\ref{assumption:coeff}, suppose that
$u\in L^p\big(\Omega;L^\infty(0,T;C^{2+\alpha/2}(\T^n))\big)$
is a classical solution of \eqref{eq:spde}.
Let $F=(F^{i,j})$ and $G=(G^{i,j})$ be defined by \eqref{eq:sources}.
Then the following estimates hold for almost every $(\omega,t)$.
\begin{enumerate}
 \renewcommand{\labelenumi}{\textup{(\roman{enumi})}}
 \item If $g\in L^p\big(\Omega;L^\infty(0,T;C^{1,\alpha,1/2}(\T^n;\R^m))\big)$,
 then there exists a constant $C=C(n,m,\alpha,K)$ such that
 \[
  \|G_t\|_{\mathcal C^{1+\alpha,1/2}}
  \le C\bigl(\|u_t\|_{C^{2+\alpha/2}}+\|g_t\|_{C^{1,\alpha,1/2}}\bigr).
 \]
 \item If $f\in L^p\big(\Omega;L^\infty(0,T;C^\alpha(\T^n))\big)$,
 then there exists a constant $C=C(n,m,\alpha,K)$ such that
 \[
  \|F_t\|_{\mathcal C^\alpha}
  \le C\bigl(\|u_t\|_{C^{2+\alpha/2}}+\|f_t\|_{C^\alpha}\bigr).
 \]
\end{enumerate}
\end{lemma}
\begin{proof}
\begin{enumerate}
\renewcommand{\labelenumi}{\textup{(\roman{enumi})}}
\item By \eqref{eq:sources},
\begin{align*}
 G_t^{i,j}
 &= \Delta_j(\theta_{i,j}g_t)+\Delta_j(\theta_{i,j}\eta_tu_t)\\
 &\quad+[\Delta_j,\theta_{i,j}](\sigma_t^\top Du_t)
    -(\sigma_t^{i,j})^\top[D\Delta_j,\theta_{i,j}]u_t\\
 &\quad+\theta_{i,j}[\Delta_j,\sigma_t^\top]Du_t
    +\theta_{i,j}(\sigma_t-\sigma_t^{i,j})^\top D\Delta_j u_t.
\end{align*}
Using Lemma~\ref{lem:local} with $(s,k)=(1+\alpha,0)$
and~\eqref{eq:log-holder-lp} with $\gamma=1/2$, we obtain
\begin{align*}
 \|\Delta_j(\theta_{i,j}g_t)\|_\infty
 &\le \|\Delta_jg_t\|_\infty
      +C2^{-j(3/2+\alpha)}\|g_t\|_{C^{1+\alpha}}\\
 &\le C\,\frac{2^{-j(1+\alpha)}}{\sqrt{1+j}}\,\|g_t\|_{C^{1,\alpha,1/2}}.
\end{align*}
Using Lemma~\ref{lem:local} with $(s,k)=(1+\alpha/2,0)$ and
Lemma~\ref{lem:log-product}, we obtain
\[
 \|\Delta_j(\theta_{i,j}\eta_tu_t)\|_\infty
 \le \|\Delta_j(\eta_tu_t)\|_\infty+C2^{-j(3+\alpha)/2}\|u_t\|_{C^2}
 \le C\,\frac{2^{-j(1+\alpha)}}{\sqrt{1+j}}\,\|u_t\|_{C^2},
\]
where we used $\|\eta_tu_t\|_{C^{1+\alpha/2}}\le C\|u_t\|_{C^2}$ and
$2^{-j(3+\alpha)/2}\sqrt{1+j}\le C_\alpha 2^{-j(1+\alpha)}$.

Using Lemma~\ref{lem:local} with $(s,k)=(1+\alpha/2,0)$ and
$(2+\alpha/2,1)$, we obtain
\[
 \|[\Delta_j,\theta_{i,j}](\sigma_t^\top Du_t)\|_\infty
 +\|[D\Delta_j,\theta_{i,j}]u_t\|_\infty
 \le C2^{-j(3+\alpha)/2}\|u_t\|_{C^{2+\alpha/2}}.
\]
By Lemma~\ref{lem:log-product} and the Lipschitz continuity of $\sigma_t$,
\begin{align*}
 &\|\theta_{i,j}[\Delta_j,\sigma_t^\top]Du_t\|_\infty
   +\|\theta_{i,j}(\sigma_t-\sigma_t^{i,j})^\top D\Delta_j u_t\|_\infty\\
 \le{}&C\,\frac{2^{-j(1+\alpha)}}{\sqrt{1+j}}\,\|u_t\|_{C^2}
       +C2^{-j/2}\|D\Delta_j u_t\|_\infty
 \le C\,\frac{2^{-j(1+\alpha)}}{\sqrt{1+j}}\,\|u_t\|_{C^{2+\alpha/2}},
\end{align*}
where we used $\|D\Delta_j u_t\|_\infty\le C2^{-j(1+\alpha/2)}\|u_t\|_{C^{2+\alpha/2}}$.
Combining these estimates, we obtain
\begin{equation}\label{eq:log-block}
 2^{j(1+\alpha)}\sqrt{1+j}\,\|G_t^{i,j}\|_\infty
 \le C\bigl(\|u_t\|_{C^{2+\alpha/2}}+\|g_t\|_{C^{1,\alpha,1/2}}\bigr).
\end{equation}
Taking the supremum over $i$ and $j$ proves (i).

\item Write $h_t=b_t\cdot Du_t+c_tu_t+f_t$ for the sum of the lower-order
drift terms and the forcing term. Then, by \eqref{eq:sources}, we have
\begin{align*}
 F_t^{i,j}
 &= \Delta_j(\theta_{i,j}h_t)
    +[\Delta_j,\theta_{i,j}](a_t:D^2u_t)
    -a_t^{i,j}:[D^2\Delta_j,\theta_{i,j}]u_t\\
 &\quad+\theta_{i,j}[\Delta_j,a_t]:D^2u_t
    +\theta_{i,j}(a_t-a_t^{i,j}):D^2\Delta_j u_t.
\end{align*}
Using Lemma~\ref{lem:local} with $h=h_t$ and $(s,k)=(\alpha/2,0)$, we obtain
\[
 \|\Delta_j(\theta_{i,j}h_t)\|_\infty
 \le \|\Delta_j h_t\|_\infty+C2^{-j(1+\alpha)/2}\|h_t\|_{C^{\alpha/2}}
 \le C2^{-j\alpha}\bigl(\|u_t\|_{C^2}+\|f_t\|_{C^\alpha}\bigr),
\]
where we used $\|\Delta_j h_t\|_\infty\le C2^{-j\alpha}\|h_t\|_{C^\alpha}$
and $(1+\alpha)/2>\alpha$.

Using Lemma~\ref{lem:local} with $(s,k)=(\alpha/2,0)$ and $(2+\alpha/2,2)$,
we obtain
\[
 \|[\Delta_j,\theta_{i,j}](a_t:D^2u_t)\|_\infty
 +\|[D^2\Delta_j,\theta_{i,j}]u_t\|_\infty
 \le C2^{-j(1+\alpha)/2}\|u_t\|_{C^{2+\alpha/2}}.
\]
Since $a_t$ is spatially $\alpha$-H\"older continuous, the convolution formula gives
\begin{align*}
 &\|\theta_{i,j}[\Delta_j,a_t]:D^2u_t\|_\infty
   +\|\theta_{i,j}(a_t-a_t^{i,j}):D^2\Delta_j u_t\|_\infty\\
 \le{}&C2^{-j\alpha}\|u_t\|_{C^2}+C2^{-j\alpha/2}\|D^2\Delta_j u_t\|_\infty
 \le C2^{-j\alpha}\|u_t\|_{C^{2+\alpha/2}},
\end{align*}
where we used $\|D^2\Delta_j u_t\|_\infty\le C2^{-j\alpha/2}\|u_t\|_{C^{2+\alpha/2}}$.
Combining these estimates, we obtain
\[
 2^{j\alpha}\|F_t^{i,j}\|_\infty
 \le C\bigl(\|u_t\|_{C^{2+\alpha/2}}+\|f_t\|_{C^\alpha}\bigr).
\]
Taking the supremum over $i$ and $j$ proves (ii).\qedhere
\end{enumerate}
\end{proof}

Finally, we turn to the proof of the a priori Schauder estimate.

\begin{proof}[Proof of Proposition~\ref{prop:apriori}]
We denote the family of localized frequency blocks of $u$ by $v=(v^{i,j})$
with $v_t^{i,j}=\Delta_j(\theta_{i,j}u_t)$.
By Lemma~\ref{lem:local-norm},
$\|v_0\|_{\mathcal C^{2+\alpha}}\le C\|u_0\|_{C^{2+\alpha}}$.
Recall that $F$ and $G$ are defined in~\eqref{eq:sources}.
It follows from Lemma~\ref{lem:forcing} that for every $0<s\le T$,
\[
 \left\{
 \begin{aligned}
 &\E\!\Bigl[\ess_{0\le t\le s}\|F_t\|_{\mathcal C^\alpha}^p\Bigr]
 \le C\,\E\!\Bigl[\ess_{0\le t\le s}
 \bigl(\|u_t\|_{C^{2+\alpha/2}}^p+\|f_t\|_{C^\alpha}^p\bigr)\Bigr]<\infty,\\
 &\E\!\Bigl[\ess_{0\le t\le s}\|G_t\|_{\mathcal C^{1+\alpha,1/2}}^p\Bigr]
 \le C\,\E\!\Bigl[\ess_{0\le t\le s}
 \bigl(\|u_t\|_{C^{2+\alpha/2}}^p+\|g_t\|_{C^{1,\alpha,1/2}}^p\bigr)\Bigr]<\infty.
 \end{aligned}
 \right.
\]
Thus, we may apply Proposition~\ref{prop:frozen} on $[0,s]$ to obtain
\[
 \E\!\left[\sup_{0\le t\le s}\|v_t\|_{\mathcal C^{2+\alpha}}^p\right]
 \le C\,\E\!\left[\|v_0\|_{\mathcal C^{2+\alpha}}^p
 +\ess_{0\le t\le s}
 \left(\|F_t\|_{\mathcal C^\alpha}^p
 +\|G_t\|_{\mathcal C^{1+\alpha,1/2}}^p\right)\right]<\infty.
\]
It follows from Lemma~\ref{lem:local-norm} that, almost surely, for
every $t\in[0,s]$, $u_t\in C^{2+\alpha}$ and
\[
 \|u_t\|_{C^{2+\alpha}}
 \le C\bigl(\|u_t\|_{L^2}+\|v_t\|_{\mathcal C^{2+\alpha}}\bigr).
\]
Combining these estimates with Lemma~\ref{lem:forcing} and using
$\|u_t\|_{L^2}\le C\|u_t\|_{C^{2+\alpha/2}}$, we obtain
\[
 \begin{aligned}
 &\E\!\Bigl[\sup_{0\le t\le s}\|u_t\|_{C^{2+\alpha}}^p\Bigr]\\
 \le{}& C\,\E\!\Bigl[\|u_0\|_{C^{2+\alpha}}^p
 +\ess_{0\le t\le T}\bigl(\|f_t\|_{C^\alpha}^p+\|g_t\|_{C^{1,\alpha,1/2}}^p\bigr)
 +\sup_{0\le t\le s}\|u_t\|_{C^{2+\alpha/2}}^p\Bigr].
 \end{aligned}
\]
By interpolation,
\[
 \|u_t\|_{C^{2+\alpha/2}}\le\varepsilon\|u_t\|_{C^{2+\alpha}}
                         +C_\varepsilon\|u_t\|_{L^2}.
\]
Choosing $\varepsilon$ sufficiently small, we obtain
\begin{equation}\label{eq:apriori-lower}
 \begin{aligned}
 &\E\!\Bigl[\sup_{0\le t\le s}\|u_t\|_{C^{2+\alpha}}^p\Bigr]\\
 \le{}& C\,\E\!\Bigl[\|u_0\|_{C^{2+\alpha}}^p
 +\ess_{0\le t\le T}\bigl(\|f_t\|_{C^\alpha}^p+\|g_t\|_{C^{1,\alpha,1/2}}^p\bigr)
 +\sup_{0\le t\le s}\|u_t\|_{L^2}^p\Bigr].
 \end{aligned}
\end{equation}

We next estimate the lower-order term. By \eqref{eq:spde}, for $0\le t\le s$,
it holds that
\begin{align*}
 \|u_t\|_{L^2}
 &\le \|u_0\|_{L^2}
   +\left\|\int_0^t(a_\rho:D^2u_\rho+b_\rho\cdot Du_\rho
                    +c_\rho u_\rho+f_\rho)\,d\rho\right\|_{L^2}\\
 &\quad+\left\|\int_0^t(\sigma_\rho^\top Du_\rho+\eta_\rho u_\rho+g_\rho)
                    \cdot dW_\rho\right\|_{L^2}.
\end{align*}
Using the Burkholder--Davis--Gundy inequality in $L^2(\T^n)$ and
the regularity of the coefficients in Assumption~\ref{assumption:coeff},
we obtain
\[
 \begin{aligned}
 \E\!\Bigl[\sup_{0\le t\le s}\|u_t\|_{L^2}^p\Bigr]
 &\le C\,\E\!\Bigl[\|u_0\|_{L^2}^p
 +\Bigl(\int_0^s(\|u_t\|_{C^2}+\|f_t\|_{C^\alpha})\,dt\Bigr)^p\\
 &\qquad+\Bigl(\int_0^s(\|u_t\|_{C^2}^2+\|g_t\|_\infty^2)\,dt\Bigr)^{p/2}\Bigr].
 \end{aligned}
\]
The contribution of $g$ is bounded using
\[
 \Bigl(\int_0^s\|g_t\|_\infty^2\,dt\Bigr)^{p/2}
 \le T^{p/2}\ess_{0\le t\le T}\|g_t\|_{C^{1,\alpha,1/2}}^p.
\]
For every $1\le p<\infty$ and $\delta>0$, Young's and H\"older's
inequalities give
\begin{align*}
 \Bigl(\int_0^s\|u_t\|_{C^2}^2\,dt\Bigr)^{p/2}
 &\le \bigl(\sup_{0\le t\le s}\|u_t\|_{C^2}\bigr)^{p/2}
       \Bigl(\int_0^s\|u_t\|_{C^2}\,dt\Bigr)^{p/2}\\
 &\le \delta\sup_{0\le t\le s}\|u_t\|_{C^{2+\alpha}}^p
       +C_{\delta,p,T}\int_0^s\|u_t\|_{C^2}^p\,dt.
\end{align*}
Combining these estimates, we obtain
\begin{align*}
 \E\!\Bigl[\sup_{0\le t\le s}\|u_t\|_{L^2}^p\Bigr]
 &\le C\,\E\!\Bigl[\|u_0\|_{L^2}^p
       +\ess_{0\le t\le T}\bigl(\|f_t\|_{C^\alpha}^p+\|g_t\|_{C^{1,\alpha,1/2}}^p\bigr)\Bigr]\\
 &\quad+C\delta\,\E\!\left[\sup_{0\le t\le s}\|u_t\|_{C^{2+\alpha}}^p\right]
       +C_\delta\int_0^s\E\|u_t\|_{C^2}^p\,dt.
\end{align*}
We substitute this bound into \eqref{eq:apriori-lower} and choose
$\delta$ sufficiently small. The result is completed by Gronwall's inequality.
\end{proof}

\section*{Use of generative AI}

The authors used OpenAI Codex to explore proof strategies, check
intermediate estimates, search the literature, and assist with drafting,
editing, and \LaTeX{} typesetting. The authors take full responsibility
for the content of this paper.

\end{document}